\documentclass[12pt]{article}

\usepackage{amsmath,amssymb}
\usepackage{type1cm}
\usepackage{amsthm}
\usepackage{mathrsfs}
\usepackage{mathtools}
\usepackage{enumerate}
\AtBeginDocument{%
   \def\MR#1{}
}
\usepackage[
    colorlinks=true,
    linkcolor=blue,
    citecolor=blue,
    urlcolor=blue
]{hyperref}

\theoremstyle{definition}
\newtheorem{theorem}{Theorem}[section]
\newtheorem{proposition}[theorem]{Proposition}
\newtheorem{lemma}[theorem]{Lemma}

\newtheorem{thm}{Theorem}

\newcommand{\Hom}{\operatorname{Hom}}
\newcommand{\Aut}{\operatorname{Aut}}
\newcommand{\End}{\operatorname{End}}
\newcommand{\LGr}{\operatorname{LGr}}
\newcommand{\Gr}{\operatorname{Gr}}

\newcommand{\GL}{\operatorname{GL}}
\newcommand{\im}{\operatorname{im}}

\title{Beyond Oort's conjecture I: Dimension of moduli of abelian varieties with extra automorphisms}
\author{Ryosuke Shimada and Teppei Takamatsu}
\date{}

\begin{document}
\maketitle

\begin{abstract}
Let $\mathscr A_g$ be the moduli space of $g$-dimensional principally
polarized abelian varieties over $\overline{\mathbb F}_p$.
Let $V$ be the open locus in $\mathscr A_g$ where the
automorphism group is $\{\pm1\}$.
Let $\mathscr S_g$ be the supersingular locus in $\mathscr A_g$.
We determine the dimensions of $\mathscr A_g\setminus V$ and $\mathscr S_g\setminus V$
for every $g\geq2$ and every prime $p$.
\end{abstract}

\section{Introduction}\label{sec:introduction}

Fix a prime $p$ and an integer $g\geq1$, and let $\mathscr A_g=\mathscr A_{g,1,N}$ be the
moduli space over $\overline{\mathbb F}_p$ of principally polarized abelian
varieties of dimension $g$ with a level $N$ structure for some integer $N$
coprime to $p$.
For an algebraically closed field $k$ of characteristic $p$ and $x\in\mathscr A_g(k)$, let $(A_x,\lambda_x)$
denote the corresponding principally polarized abelian variety.
The Newton stratification of $\mathscr A_g$ is defined by the isogeny class of
$A_x[p^\infty]$.
Let $\mathscr S_g$ denote the unique closed Newton stratum of $\mathscr A_g$,
called the supersingular locus.
Then $x$ lies in $\mathscr S_g$ if and only if $A_x$ is isogenous to a product of
$g$ copies of a supersingular elliptic curve.

Chai and Oort \cite{ChaiOortMonodromy} proved that generically on each
non-supersingular Newton stratum of $\mathscr A_g$, one has
$\Aut(A_x,\lambda_x)=\{\pm1\}$.
Oort \cite[Problem~4]{EMOOpenProblems} also conjectured that, for $g\geq2$,
there is an open dense subscheme $U\subseteq\mathscr S_g$ such that
$\Aut(A_x,\lambda_x)=\{\pm1\}$ for every $x\in U(\overline{\mathbb F}_p)$.
Ibukiyama \cite{Ibukiyama20} and Karemaker and Pries \cite{KP19}
independently proved the conjecture for $g=2$ and $p>2$.
Ibukiyama also showed that it fails for $(g,p)=(2,2)$.
Karemaker, Yobuko and Yu \cite{KYY21} proved it for $g=3$ and $p>2$ and
showed that it fails for $(g,p)=(3,2)$. Dragutinovi\'c \cite{Dragutinovic24}
proved the conjecture for $g=4$ and $p>2$, and also gave a new proof for
$g=3$ and $p>2$.

The first proof of the conjecture for infinitely many values of $g$ was given
by Karemaker and Yu \cite{KY24}, who treated all even $g$ and $p\geq5$.
They also showed that the conjecture fails for $(g,p)=(4,2)$ by proving
that $\Aut(A_x,\lambda_x)\cong\{\pm1\}^2$ for every geometric generic
point $x$ of $\mathscr S_4$ in this case \cite[Theorem~7.1]{KY24}.
Viehmann \cite{ViehmannOort} gave a general proof of the conjecture for
$g\geq2$ and $(g,p)\notin\{(2,2),(3,2),(4,2)\}$.
Subsequently, Karemaker and Yu \cite{KaremakerYuOdd} gave an independent proof
for $g\geq2$ and $p>2$.

Both $\mathscr A_g$ and $\mathscr S_g$ are equidimensional and have dimensions
$\frac{g(g+1)}{2}$ and $\bigl\lfloor\frac{g^2}{4}\bigr\rfloor$, respectively
(cf.\ \cite{OortStratification}, \cite{LiOort}).
Let $V\subset\mathscr A_g$ be the open subscheme characterized by
$$V(\overline{\mathbb F}_p)=\{x\in\mathscr A_g(\overline{\mathbb F}_p)\mid \Aut(A_x,\lambda_x)=\{\pm1\}\}.$$
If $N=1$ and $g\geq3$, then $V$ coincides with the smooth locus of the coarse moduli scheme of $\mathscr A_g$ (cf.\ \cite{Oort77}).
Oort's conjecture is equivalent to
$\operatorname{codim}_{\mathscr S_g}(\mathscr S_g\setminus V)\geq1$.
After the results mentioned above, the authors \cite{ShimadaTakamatsu} proved that
$\operatorname{codim}_{\mathscr S_g}(\mathscr S_g\setminus V)\geq2$
for $g\geq4$ and $p\geq5$.
The proof suggests that this lower bound is far from sharp for large $g$.
This observation led us to the following result.

\begin{thm}[Theorem~\ref{thm:main-ambient} and Theorem~\ref{thm:main-supersingular}]\label{thm:main}
Assume that $g\geq2$. Then
$$
 \dim(\mathscr A_g\setminus V)=1+\frac{g(g-1)}{2},
 \qquad
 \operatorname{codim}_{\mathscr A_g}(\mathscr A_g\setminus V)=g-1.
$$
If $p\geq5$, then
$$
 \dim(\mathscr S_g\setminus V)=\left\lfloor\frac{(g-1)^2}{4}\right\rfloor,
 \qquad
 \operatorname{codim}_{\mathscr S_g}(\mathscr S_g\setminus V)
       =\left\lfloor\frac g2\right\rfloor.
$$
\end{thm}

If $(A,\lambda)$ is a product of two positive-dimensional principally
polarized abelian varieties, then $\Aut(A,\lambda)\ne\{\pm1\}$.
Since the product morphisms $\mathscr A_1\times\mathscr A_{g-1}\to\mathscr A_g$
and $\mathscr S_1\times\mathscr S_{g-1}\to\mathscr S_g$ are finite, we obtain
the upper bounds
$$
\begin{aligned}
 \operatorname{codim}_{\mathscr A_g}(\mathscr A_g\setminus V)
 &\leq\dim\mathscr A_g-\dim(\mathscr A_1\times\mathscr A_{g-1})=g-1,\\
 \operatorname{codim}_{\mathscr S_g}(\mathscr S_g\setminus V)
 &\leq\dim\mathscr S_g-\dim(\mathscr S_1\times\mathscr S_{g-1})
 =\left\lfloor\frac g2\right\rfloor.
\end{aligned}
$$
Theorem~\ref{thm:main} asserts that equality holds in the first bound
for every $p$ and in the second for $p\geq5$.
For $g\geq3$, Oort \cite{Oort77} proved that
$\operatorname{codim}_{\mathscr A_g}(\mathscr A_g\setminus V)\geq2$.
Over $\mathbb C$, the equality
$\operatorname{codim}_{\mathscr A_g}(\mathscr A_g\setminus V)=g-1$
follows from the results of Ciliberto and van der Geer
\cite[Remark~7.4]{CilibertoVanDerGeerAM}.

The following theorem gives the dimension of $\mathscr S_g\setminus V$ in the remaining cases.

\begin{thm}[Theorem~\ref{thm:main-characteristic-three} and Theorem~\ref{thm:main-characteristic-two}]\label{thm:small-characteristic}
Assume that $g\geq2$.
If $p=3$, then
$$
 \dim(\mathscr S_g\setminus V)=
 {\let\quad\enspace\begin{cases}
  3 & \text{if } g=4,\\
  \left\lfloor\frac{(g-1)^2}{4}\right\rfloor & \text{otherwise}
 \end{cases}},
 \;
 \operatorname{codim}_{\mathscr S_g}(\mathscr S_g\setminus V)=
 \begin{cases}
  1 & \text{if } g=4,\\
  \left\lfloor\frac g2\right\rfloor & \text{otherwise}.
 \end{cases}
$$
If $p=2$, then
$$
 \dim(\mathscr S_g\setminus V)=
 {\let\quad\enspace\begin{cases}
  4 & \text{if } g=4,\\
  8 & \text{if } g=6,\\
  \left\lfloor\frac{(g-1)^2}{4}\right\rfloor+1 & \text{otherwise}
 \end{cases}},
 \;
 \operatorname{codim}_{\mathscr S_g}(\mathscr S_g\setminus V)=
 \begin{cases}
  0 & \text{if } g=4,\\
  1 & \text{if } g=6,\\
  \left\lfloor\frac g2\right\rfloor-1 & \text{otherwise}.
 \end{cases}
$$
\end{thm}

We now outline the proofs of Theorems~\ref{thm:main}
and~\ref{thm:small-characteristic}, given in
\S\ref{sec:numerical-bounds} and \S\ref{sec:completion},
respectively.
By Lemma~\ref{lem:reduction}, it suffices to consider triples
$(A,\lambda,u)$, where $(A,\lambda)$ is a principally polarized
abelian variety and $u\in\Aut(A,\lambda)\setminus\{\pm1\}$
either has prime order or satisfies $u^2=-1$.
Suppose that $u$ has prime order $\ell$. Put
\[
 B=(\ker(u-1)^\circ)_{\mathrm{red}},
 \qquad C=\im(u-1),
\]
and let $\lambda_B$ and $\lambda_C$ be the restrictions of $\lambda$
to $B$ and $C$, respectively.
By Lemma~\ref{lem:prime-order-decomposition}, $u$ acts trivially
on $B$ and satisfies $\Phi_\ell(u|_C)=0$, where $\Phi_\ell$ is
the $\ell$-th cyclotomic polynomial.
Moreover, $(A,\lambda)$ is obtained by gluing
$(B,\lambda_B)$ and $(C,\lambda_C)$ along an anti-isometry
$\phi\colon\ker\lambda_B\xrightarrow{\sim}\ker\lambda_C$.

This reduces the problem to bounding the dimensions of the moduli
spaces of $(B,\lambda_B)$ and $(C,\lambda_C,u|_C)$ and the space
of anti-isometries $\phi$.
We bound the dimension of the latter by $m(m+1)/2$, where
$m=\dim\operatorname{Lie}(\ker\lambda_B)$
(Lemma~\ref{lem:anti-isometry-dimension}).
We also obtain complementary bounds by fixing one of the two factors
and using a tangent space argument to bound the dimension of the family
of the other factor together with the gluing data
(Lemma~\ref{lem:fixed-c-gluing}).

We first treat the case where the order of $u$ is prime to $p$.
In this case, the action of $u$ on $A[p^\infty]$ gives rise to
an unramified PEL datum.
We obtain the desired upper bounds for both $\mathscr A_g\setminus V$
and $\mathscr S_g\setminus V$ from the dimensions of the corresponding
Shimura variety and its supersingular locus
(Proposition~\ref{prop:tame}).
By Lemma~\ref{lem:reduction}, this already proves
Theorem~\ref{thm:main} when $p>2g+1$.

For $\mathscr A_g\setminus V$, suppose that $u$ has order $p$
and that $B\ne0$.
Put $b=\dim B$ and $c=\dim C$.
By Lemma~\ref{lem:fixed-c-gluing}, for fixed $(C,\lambda_C,u|_C)$,
the dimension of the family of $(B,\lambda_B)$ together with
the gluing data is at most $b(b+1)/2$.
Allowing $(C,\lambda_C,u|_C)$ to vary, we obtain the upper bound
\[
 \frac{b(b+1)}{2}+\frac{c(c+1)}{2}
 \leq 1+\frac{g(g-1)}{2}
\]
for the dimension of the corresponding locus.
We treat the remaining cases by studying the action of $u$ on
$\operatorname{Lie}A$ and its implications for the first-order
deformations of $(A,\lambda)$
(Lemma~\ref{lem:quadratic-wild}).
This completes the proof for $\mathscr A_g\setminus V$
(Theorem~\ref{thm:main-ambient}).

For $\mathscr S_g\setminus V$, we use the supersingularity of both
$B$ and $C$. Suppose first that $p\geq5$, so that only automorphisms of
order $p$ remain to be considered. Write $b=\dim B$, $c=\dim C$, and
$\operatorname{rank}\ker\lambda_B=\operatorname{rank}\ker\lambda_C=p^{2h}$.

To estimate the contribution of $(B,\lambda_B)$, we pass to a principally
polarized quotient $(D,\lambda_D)$ of $B$ together with a subgroup scheme
$L\subseteq D[p]$ of rank $p^h$ killed by the relative Frobenius
(Lemma~\ref{lem:principally-polarized-quotient}).
For a fixed $(D,\lambda_D)$, the choices of $L$ correspond to
$\mathbf F$-stable $h$-dimensional subspaces of $\ker\mathbf V$
in the covariant Dieudonn\'e module $\mathbb D(D[p])$.
The ambient Grassmannian $\Gr(h,\ker\mathbf V)$ has dimension
$h(b-h)$, since $\dim\ker\mathbf V=\dim D=b$.
For $p\geq5$, it suffices to add this dimension to
$\dim\mathscr S_b$ (Lemma~\ref{lem:small-pol-ss}).

To estimate the contribution of $(C,\lambda_C,u|_C)$, we exploit
the relation $\Phi_p(u|_C)=0$, which gives rise to an action of
$\mathbb Z_p[\zeta_p]$ on the Dieudonn\'e module of $C[p^\infty]$.
This allows us to apply the dimension formula for basic affine
Deligne--Lusztig varieties for general linear groups over
$\mathbb Q_p(\zeta_p)$ (Lemma~\ref{lem:wild-c} (i)).
Combining these estimates with those for the gluing data,
we obtain the desired upper bound for $\dim(\mathscr S_g\setminus V)$
(Theorem~\ref{thm:main-supersingular}).

The proof of Theorem~\ref{thm:small-characteristic} in characteristics
$2$ and $3$ is more involved.
Among other refinements, we sharpen the Grassmannian bound using
the Jordan types of $\mathbf F$-stable subspaces
(Lemma~\ref{lem:semilinear-stable-subspaces})
and Harashita's dimension formula for the $a$-number strata
\cite[Theorem~3.15 (1)]{Harashita04}
(see Lemma~\ref{lem:small-pol-ss}).
In certain cases, we also construct families of dimension larger
than that of $\mathscr S_1\times\mathscr S_{g-1}$
to obtain the desired lower bounds.


\textbf{Acknowledgments:}
The first author was supported by JSPS KAKENHI Grant Number JP25K23334.
The second author was supported by JSPS KAKENHI Grant Number JP25K17228.
The first author worked on this paper during a stay at UC Berkeley supported by the JSPS
Overseas Research Fellowship. The first author would like to thank the university and
his host, Sug Woo Shin, for their hospitality.

\medskip

\noindent
\textbf{Disclosure of AI use.}
The authors used OpenAI's ChatGPT to explore proof strategies,
develop and check mathematical arguments, verify numerical
calculations, search for relevant references, and improve the
exposition.
The authors take full responsibility for the contents of this paper.

\section{Automorphisms and decomposition}\label{sec:moduli}
We may assume $N\geq3$, so that $\mathscr A_g$ is a fine
moduli scheme. In this section, let $k$ be an algebraically closed field of characteristic $p$.

\subsection{Decomposition of abelian varieties}
Let $(A,\lambda)$ be a polarized abelian variety of dimension $g$ over $k$ with
$\deg\lambda=p^{2h}$ for some $h\geq0$.

\begin{lemma}\label{lem:reduction}
Assume that $h=0$ and $\Aut(A,\lambda)\supsetneq\{\pm1\}$.
Then some $u\in\Aut(A,\lambda)\setminus\{\pm1\}$ has odd prime order
$\ell\leq2g+1$ or satisfies $u^2=\pm1$.
\end{lemma}

\begin{proof}
By Cauchy's theorem, $\Aut(A,\lambda)/\{\pm1\}$ has an element of prime order
$\ell$. If $u$ is a lift, then $u^\ell=\pm1$. If $\ell=2$, this gives $u^2=\pm1$.
If $\ell$ is odd, one of $u$ and $-u$ has order $\ell$. Hence
$\ell\leq2g+1$ by \cite[Proposition~A1 (1)(i)]{Sekiguchi82}.
\end{proof}

For a prime $\ell$, put $\Phi_\ell(T)=1+T+\cdots+T^{\ell-1}\in\mathbb Z[T]$.
The following lemma follows from the proof of \cite[Proposition~A1 (1)(i)]{Sekiguchi82}
(see formula~$(*)$ on p.~207).

\begin{lemma}\label{lem:cyclotomic-degree}
Let $u\in\End(A)^\times$.
If $p>2$ and $\Phi_p(u)=0$, then $u-1$ is an isogeny of degree $p^{\frac{2g}{p-1}}$.
\end{lemma}

For a polarization $\lambda$, let
$e_\lambda\colon \ker\lambda\times\ker\lambda\to\mathbb G_m$
denote the Weil pairing, which is perfect and alternating.
For finite commutative group schemes $H_1$ and $H_2$ with perfect alternating
pairings $e_1$ and $e_2$ valued in $\mathbb G_m$, an isomorphism
$\varphi\colon H_1\to H_2$ is an anti-isometry if
$e_2(\varphi(x),\varphi(y))=e_1(x,y)^{-1}$ for all $x,y\in H_1$.

\begin{lemma}\label{lem:prime-order-decomposition}
Assume that $h=0$. Let $u\in\Aut(A,\lambda)$ have prime order $\ell$. Let $B$ be the reduced
identity component of $\ker(u-1)$, and put $C=\im(u-1)$.
Let $\lambda_B\colon B\to B^\vee$ and $\lambda_C\colon C\to C^\vee$ be the
restrictions of $\lambda$ to $B$ and $C$, respectively.
\begin{enumerate}[(i)]
\item Set $H\coloneqq B\times_A C$. Then $\ker\lambda_B=\ker\lambda_C=H$.
\item The addition map $m\colon B\times C\to A$ is an isogeny satisfying
$m^\vee\lambda m=\lambda_B\times\lambda_C$.
The map $\phi\colon H\to H$, $x\mapsto -x$, is an anti-isometry with
graph $\Gamma_\phi=\ker m$.
\item We have $\Phi_\ell(u|_C)=0$, $\ell H=0$, and $u|_H=1$.
The rank of $H$ is a power of $\ell^2$.
\end{enumerate}
\end{lemma}

\begin{proof}
Let $i\colon B\hookrightarrow A$ and $j\colon C\hookrightarrow A$ be the inclusions.
Since $ui=i$ and $u^\vee\lambda u=\lambda$, we have $i^\vee\lambda(u-1)=0$.
Thus $i^\vee\lambda j=0$ and hence $j^\vee\lambda i=(i^\vee\lambda j)^\vee=0$.
We obtain $B=\ker(j^\vee\lambda)$ and $C=\ker(i^\vee\lambda)$,
since the two kernels are abelian subvarieties of dimensions
$\dim A-\dim C=\dim B$ and $\dim A-\dim B=\dim C$, respectively
(see \cite[(42)]{KaniHurwitz}, for example).
Since $\lambda_B=i^\vee\lambda i$ and $\lambda_C=j^\vee\lambda j$, we have
$\ker\lambda_B=i^{-1}(C)=H$ and $\ker\lambda_C=j^{-1}(B)=H$.
This proves (i).

Since $\ker m\cong H$ is finite and $\dim B+\dim C=\dim A$,
the map $m$ is an isogeny.
The identities $m^\vee=(i^\vee,j^\vee)$ and $i^\vee\lambda j=j^\vee\lambda i=0$
give $m^\vee\lambda m=\lambda_B\times\lambda_C$.
We have
$$
e_{\lambda_B}(x,y)e_{\lambda_C}(-x,-y)
  =e_{m^\vee\lambda m}\bigl((x,-x),(y,-y)\bigr)=e_\lambda(0,0)=1
$$
for $x,y\in H$.
For the second equality, see \cite[(38)]{KaniHurwitz}, for example.
Thus $\phi$ is an anti-isometry.
It is clear that $\ker m=\Gamma_\phi=\{(x,-x)\mid x\in H\}$.
This proves (ii).

The identity $\Phi_\ell(u)(u-1)=0$ gives $\Phi_\ell(u|_C)=0$.
We have $u|_H=1$ since $H\subset B$.
Since $H\subset C$, we have $\Phi_\ell(u|_H)=0$ and hence $\ell H=0$.
Thus the rank of $H$ divides the
rank $\ell^{2\dim B}$ of $B[\ell]$. It is a square since it equals
the degree of the polarization $\lambda_B$.
Hence the rank of $H$ is a power of $\ell^2$. This proves (iii).
\end{proof}

For a finite commutative group scheme $H$, we denote its
Cartier dual by $H^D$.
We write $\mathbb D$ for the covariant Dieudonn\'e functor.
We write $\mathbf{F}$ for Frobenius and $\mathbf{V}$ for Verschiebung on Dieudonn\'e modules.

\begin{lemma}\label{lem:principally-polarized-quotient}
Assume that $\ker\lambda\subseteq A[p]$.
Then the perfect pairing on $\mathbb D(\ker\lambda)$
induced by $e_\lambda$ is alternating, even when $p=2$.
Moreover, the following assertions hold.
\begin{enumerate}[(i)]
\item There exists a subgroup scheme $K\subseteq\ker\lambda$ of rank $p^h$ such that $\mathbb D(K)$ is Lagrangian and
$\im\mathbf{V}\subseteq\mathbb D(K)\subseteq\ker\mathbf{F}$ in $\mathbb D(\ker\lambda)$.
If $\dim_k\operatorname{Lie}(\ker\lambda)=h$, then $K$ is unique and $\mathbb D(K)=\ker\mathbf{F}=\im\mathbf{V}$.

\item For such a $K$, let $q\colon A\to D=A/K$ be the quotient map.
There is a principal polarization $\lambda_D$ on $D$ with $\lambda=q^\vee\lambda_Dq$.
The subgroup $L=\ker(q^\vee\lambda_D)\subseteq D[p]$ has rank $p^h$, is isomorphic to $K^D$, and is killed by the relative Frobenius $D\to D^{(p)}$.
If $h=1$ and $A$ is supersingular, then $L\cong\alpha_p$.

\item Conversely, let $(D,\lambda_D)$ be a principally polarized abelian variety of dimension $g$ over $k$, and let $L\subseteq D[p]$ be a subgroup scheme of rank $p^h$ killed by the relative Frobenius.
There exists a triple $(A,\lambda,K)$ satisfying (i) such that the construction in (ii) gives $(D,\lambda_D,L)$.
We have $\deg\lambda=p^{2h}$ and $\ker\lambda\subseteq A[p]$.
The triple $(A,\lambda,K)$ is unique up to isomorphism.
\end{enumerate}
\end{lemma}

\begin{proof}
We first prove the assertion about the pairing.
Since $\ker\lambda\subseteq A[p]$,
the isogeny $\mu:=p\lambda^{-1}\colon A^\vee\to A$
induces a surjection $A^\vee[p]\to\ker\lambda$.
By the functoriality of the Weil pairing
\cite[Proposition~11.21(ii)]{Moonen}, we have
\[
e_\lambda(\mu x,\mu y)=e_{p,A}(\mu x,y)
\]
for $x,y\in A^\vee[p]$, where $e_{p,A}$ denotes
the Weil pairing between $A[p]$ and $A^\vee[p]$.
Since $\mu$ is symmetric, the pairing on Dieudonn\'e
modules corresponding to the right-hand side is the
reduction modulo $p$ of a skew-symmetric bilinear form
on $\mathbb D(A^\vee[p^\infty])$.
The latter is alternating since $W(k)$ is
$2$-torsion-free.
The assertion follows from the surjectivity of
$\mathbb D(A^\vee[p])\to\mathbb D(\ker\lambda)$.

We now prove (i).
Since $\ker\lambda\subseteq A[p]$, we have
\[
\im\mathbf V\subseteq\ker\mathbf F
=(\im\mathbf V)^\perp
\]
in $\mathbb D(\ker\lambda)$, where ${}^\perp$
is taken with respect to the perfect alternating
pairing induced by $e_\lambda$.
Thus $\im\mathbf V$ is isotropic and is contained
in a Lagrangian subspace.
Every such Lagrangian subspace is contained in
$\ker\mathbf F$ and is therefore stable under
$\mathbf F$ and $\mathbf V$.
This proves the existence of $K$.
If $\dim_k\operatorname{Lie}(\ker\lambda)=h$, then
$\dim_k\ker\mathbf F=\dim_k\ker\mathbf V
=\dim_k\im\mathbf V=h$.
Thus $\im\mathbf V=\ker\mathbf F$ and $K$ is unique.
This proves (i).

By \cite[Proposition 11.25]{Moonen}, the polarization $\lambda$ descends to a principal polarization $\lambda_D$ on $D$ with $\lambda=q^\vee\lambda_Dq$.
Put $L=\ker(q^\vee\lambda_D)=q(\ker\lambda)\subseteq D[p]$.
Then $L = \lambda_D^{-1} (\ker (q^{\vee})) \cong \ker (q^{\vee}) \cong K^D$ has rank $p^h$, and $\mathbf{F}\mathbb D(K)=0$ gives $\mathbf{V}\mathbb D(L)=0$ on $\mathbb D(D[p])$.
Thus the relative Frobenius $D\to D^{(p)}$ kills $L$.
If $h=1$ and $A$ is supersingular, then $D$ is supersingular and $L$ is a local-local group scheme of rank $p$.
Hence $L\cong\alpha_p$.
This proves (ii).

Conversely, put $A=(D/L)^\vee$ and let $q\colon A\to D$ be the dual of the quotient map $D\to D/L$ followed by $\lambda_D^{-1}$.
Put $\lambda=q^\vee\lambda_Dq$ and $K=\ker q$.
Since $\deg q=p^h$, we have $\deg\lambda=p^{2h}$.
Since the relative Frobenius kills $L$, we have $\mathbb D(L)\subseteq\ker\mathbf{V}=\im\mathbf{F}$ in $\mathbb D(D[p])$.
The subgroup $L$ is isotropic for $e_{p\lambda_D}$ because $\im\mathbf{F}$ is isotropic.
Thus $p\lambda_D$ descends to $p\lambda^{-1}$ on $D/L$ along the quotient map $q^\vee\lambda_D$.
Since $[p]_A=(p\lambda^{-1})\lambda$ kills $\ker\lambda$, we have $\ker\lambda\subseteq A[p]$.
Since $\lambda=q^\vee\lambda_Dq$ with $\lambda_D$ principal, by \cite[Proposition 11.25]{Moonen}, $\ker q\cong L^D$ is Lagrangian in $\ker\lambda$.
The equality $\mathbf{V}\mathbb D(L)=0$ gives $\mathbb D(K)\subseteq\ker\mathbf{F}$.
Since $\mathbb D(K)$ is Lagrangian and $\ker\mathbf{F}=(\im\mathbf{V})^\perp$, we have $\im\mathbf{V}\subseteq\mathbb D(K)$.
The two constructions are clearly inverse to each other up to isomorphism.
This proves (iii).
\end{proof}

Let $S$ be a scheme, and let $H_1,H_2$ be finite locally free commutative $S$-group schemes.
The functor in abelian groups $\underline{\Hom}_{S}(H_1,H_2)$ on $(\mathrm{Sch}/S)$ defined by
$T\mapsto\Hom_{T\text{-}\mathrm{gp}}(H_{1,T},H_{2,T})$ is representable by an affine group scheme of finite type over $S$
(cf.\ \cite[Lemma~2.1.3]{ConradReductive}).
Given perfect alternating pairings $e_1,e_2$ valued in $\mathbb G_{m,S}$, let
$\underline{\operatorname{Isom}}^{-}_{S}((H_1,e_1),(H_2,e_2))$
(resp.~$\underline{\operatorname{Isom}}_{S}((H_1,e_1),(H_2,e_2))$)
denote the closed subscheme of $\underline{\Hom}_{S}(H_1,H_2)$ whose $T$-points are the isomorphisms
$\varphi\colon H_{1,T}\xrightarrow{\sim}H_{2,T}$ such that
$(e_2)_T\circ(\varphi\times\varphi)$ equals $(e_1)_T^{-1}$ (resp.~$(e_1)_T$).
If $S=\operatorname{Spec}k$ and $\operatorname{rank}H_i=\ell^{h_i}$ for a prime $\ell\ne p$, then
$\underline{\Hom}_{k}(H_1,H_2)$ and
$\underline{\operatorname{Isom}}^{-}_{k}((H_1,e_1),(H_2,e_2))$ are finite over $k$
(cf.\ \cite[Exp.~X, Lemme~4.2]{SGA3II}).

We use the following lemma to treat the case $\ell=p$ in \S\ref{sec:ss-extra} and \S\ref{sec:small-characteristic-upper-bounds}.

\begin{lemma}\label{lem:anti-isometry-dimension}
Let $(B,\lambda_B)$ and $(C,\lambda_C)$ be polarized abelian varieties over $k$.
Then
$\dim\underline{\operatorname{Isom}}^{-}_{k}\bigl((\ker\lambda_B,e_{\lambda_B}),(\ker\lambda_C,e_{\lambda_C})\bigr)\leq\frac{m(m+1)}{2}$,
where $m=\dim_k\operatorname{Lie}(\ker\lambda_B)$.
\end{lemma}

\begin{proof}
We may assume that
$\underline{\operatorname{Isom}}^{-}_{k}\bigl((\ker\lambda_B,e_{\lambda_B}),(\ker\lambda_C,e_{\lambda_C})\bigr)$
is nonempty.
We identify
$\underline{\operatorname{Isom}}^{-}_k\bigl((\ker\lambda_B,e_{\lambda_B}),(\ker\lambda_C,e_{\lambda_C})\bigr)$
with $\underline{\operatorname{Isom}}_k\bigl((\ker\lambda_B,e_{\lambda_B}),(\ker\lambda_B,e_{\lambda_B})\bigr)$
by choosing an anti-isometry.
Put $H=\ker\lambda_B$ and $e=e_{\lambda_B}$.

Since $I\coloneqq\underline{\operatorname{Isom}}_k\bigl((H,e),(H,e)\bigr)$ is a group scheme,
it suffices to bound the dimension of $T_{\mathrm{id}}I$ by $\frac{m(m+1)}{2}$.
Put $P=\Hom_{k\text{-}\mathrm{gp}}(H,\mathbb G_a)$.
By \cite[Exp.~II, Corollaire~4.2.3]{SGA3I}, we have $P\cong\operatorname{Lie}(H^D)$.
The perfect pairing gives $H^D\cong H$, so $\dim_k P=m$.
Let $R=k[\varepsilon]$ be the ring of dual numbers.
The elements of $T_0\underline{\Hom}_k(H,H^D)$ are the homomorphisms
$f\colon H_R\to(H^D)_R$ of $R$-group schemes with $f|_{\varepsilon=0}=0$.
The map $H_R\times_R H_R\to\mathbb G_{m,R}$ given by $(x,y)\mapsto f(x)(y)$
defines an element of $\mathcal O(H_R\times_R H_R)^\times$.
Since the coordinate ring $\mathcal O(H_R\times_R H_R)$ is canonically identified with $\mathcal O(H\times_k H)\oplus\varepsilon\mathcal O(H\times_k H)$
and $f|_{\varepsilon=0}=0$, this element is of the form $1+\varepsilon\delta$ with $\delta\in\mathcal O(H\times_k H)$.
By \cite[Lemma~3.3(i)]{BrionHomomorphisms}, we have natural isomorphisms
\[
T_0\underline{\Hom}_k(H,H^D)
\cong \Hom_{k\text{-gp}}(H,\operatorname{Lie}(H^D))
\cong P\otimes_k P.
\]
Here we regard $\operatorname{Lie}(H^D)$ as a vector group
and use the identification $\operatorname{Lie}(H^D)\cong P$.
Under the natural inclusion
$P\otimes_k P\subseteq\mathcal O(H\times_k H)$,
this isomorphism sends $f$ to $\delta$.

An element of $T_{\mathrm{id}}I$ is an $R$-isometry $\phi$ of
$(H_R,e_R)$ with $\phi|_{\varepsilon=0}=\mathrm{id}$.
The pairing $e_R$ gives the isomorphism $H_R\xrightarrow{\sim}(H^D)_R$, $x\mapsto e_R(x,-)$.
Let $f\colon H_R\to(H^D)_R$ be the composite of $\phi-\mathrm{id}\colon H_R\to H_R$ with this isomorphism.
Then $f(x)(y)=e_R((\phi-\mathrm{id})x,y)$, and $f\in T_0\underline{\Hom}_k(H,H^D)$
since $(\phi-\mathrm{id})|_{\varepsilon=0}=0$.
Let $\delta\in P\otimes_k P$ be the image of $f$ under the isomorphism
$T_0\underline{\Hom}_k(H,H^D)\cong P\otimes_k P$, so $f(x)(y)=1+\varepsilon\delta(x,y)$.
Since $\phi y$ reduces to $y$, we have $\delta(x,\phi y)\equiv\delta(x,y)\pmod{\varepsilon}$.
Thus $f(x)(\phi y)-f(x)(y)=\varepsilon(\delta(x,\phi y)-\delta(x,y))=0$ since $\varepsilon^2=0$.
We obtain
$$
 e_R(x,y)=e_R(\phi x,\phi y)
 =e_R(x,\phi y)f(x)(y)
 =e_R(x,y)f(x)(y)f(y)(x)^{-1}.
$$
Hence $f(x)(y)=f(y)(x)$, so $\delta(x,y)=\delta(y,x)$.
The map $\phi\mapsto f$ is injective because $e$ is perfect.
Thus $\phi\mapsto \delta$ gives a linear injection
$T_{\mathrm{id}}I\hookrightarrow\{\delta\in P\otimes_k P\mid \delta(x,y)=\delta(y,x)\}$.
This subspace has dimension $\frac{m(m+1)}{2}$, which gives the bound.
\end{proof}

\subsection{Dimension estimates}
Fix a prime $\ell$.
Let $\mathscr A_{g,d,1}$ denote the moduli stack over $\overline{\mathbb F}_p$ of
polarized abelian schemes $(A,\lambda)$ of relative dimension $g$ with $\deg(\lambda)=d^2$ (without level structure).
For $b,h\in\mathbb Z_{\geq0}$, let $\mathscr B_{b,\ell^h}$ be the closed
substack of $\mathscr A_{b,\ell^h,1}$
parametrizing polarized abelian schemes $(A,\lambda)$ with
$\deg(\lambda)=\ell^{2h}$ and $\ker\lambda\subset A[\ell]$.
For $c,h\in\mathbb Z_{\geq0}$, let $\mathscr I_{c,\ell^h}$ denote the inertia stack of $\mathscr B_{c,\ell^h}$.
Its objects over a scheme $T$ are triples $(A,\lambda,u)$ with
$(A,\lambda)\in\mathscr B_{c,\ell^h}(T)$ and $u\in\Aut_T(A,\lambda)$.
The morphism $\mathscr I_{c,\ell^h}\to\mathscr B_{c,\ell^h}$ that forgets $u$
is finite.
Let $\mathscr C_{c,\ell^h}$ be the closed substack of $\mathscr I_{c,\ell^h}$
defined by $\Phi_\ell(u)=0$.
Let $\mathscr C_{c,\ell^h}^0$ be the closed substack of
$\mathscr C_{c,\ell^h}$ defined by $u|_{\ker\lambda}=1$. Thus $\mathscr A_{g,d,1}$, $\mathscr B_{b,\ell^h}$,
$\mathscr I_{c,\ell^h}$, $\mathscr C_{c,\ell^h}$ and $\mathscr C_{c,\ell^h}^0$
are separated Deligne--Mumford stacks of finite type over $\overline{\mathbb F}_p$.

Let $(\mathcal X,\lambda_{\mathcal X})$ be the universal principally polarized abelian scheme over
$\mathscr A_g$. The functor in groups
$\underline{\Aut}(\mathcal X,\lambda_{\mathcal X})$ on
$(\mathrm{Sch}/\mathscr A_g)$ defined by
$T\mapsto\Aut_T(\mathcal X_T,(\lambda_{\mathcal X})_T)$ is representable by a
group scheme over $\mathscr A_g$.
The structure morphism
$\pi\colon\underline{\Aut}(\mathcal X,\lambda_{\mathcal X})\to\mathscr A_g$
is finite and unramified (cf.\ \cite[Lemma~11.2.3]{KatzSarnak}).
We have
$$
\begin{gathered}
 \underline{\Aut}(\mathcal X,\lambda_{\mathcal X})(k)
 =\{(x,u)\mid x\in\mathscr A_g(k),\
               u\in\Aut(A_x,\lambda_x)\},\\
 \pi\bigl(\{(x,u)\in\underline{\Aut}(\mathcal X,\lambda_{\mathcal X})(k)
                   \mid u\ne\pm1\}\bigr)
 =(\mathscr A_g\setminus V)(k).
\end{gathered}
$$
Here $k$ is any algebraically closed field of characteristic $p$.

\begin{lemma}\label{lem:fixed-c-gluing}
Let $Y\subseteq\underline{\Aut}(\mathcal X,\lambda_{\mathcal X})$ be an integral locally closed subscheme.
Fix a geometric generic point $y:\operatorname{Spec}\Omega\to Y$ and let $(A_y,\lambda_y,u_y)$ be the corresponding triple.
Assume that $\operatorname{ord}(u_y)=\ell$.
Define $B_y,C_y,H_y$ from $(A_y,\lambda_y,u_y)$ as in Lemma~\ref{lem:prime-order-decomposition}.
Put $b=\dim B_y$ and $c=\dim C_y$, and write $\operatorname{rank}H_y=\ell^{2h}$ with $h\geq0$.
Let $\mathscr B'\subseteq\mathscr B_{b,\ell^h}$ and $\mathscr C'\subseteq\mathscr C_{c,\ell^h}^0$ be locally closed substacks such that $(B_y,\lambda_{B_y})\in\mathscr B'(\Omega)$ and $(C_y,\lambda_{C_y},u_y|_{C_y})\in\mathscr C'(\Omega)$. Then
\begin{align*}
 \dim Y &\leq \frac{b(b+1)}{2}+\dim\mathscr C',\qquad
 \dim Y\leq \dim\mathscr B'+\frac{c(c+1)}{2},\\
 \dim Y &\leq \dim\mathscr B'+\dim\mathscr C'+\max_{B,C}\dim
  \underline{\operatorname{Isom}}^{-}_{\overline{\mathbb F}_p}
  \bigl((\ker\lambda_B,e_{\lambda_B}),(\ker\lambda_C,e_{\lambda_C})\bigr),
\end{align*}
where $(B,\lambda_B)$ and $(C,\lambda_C,u_C)$ vary in
$\mathscr B'(\overline{\mathbb F}_p)$ and $\mathscr C'(\overline{\mathbb F}_p)$, respectively.
\end{lemma}
Note that $(B_y,\lambda_{B_y})\in\mathscr B_{b,\ell^h}(\Omega)$ and $(C_y,\lambda_{C_y},u_y|_{C_y})\in\mathscr C_{c,\ell^h}^0(\Omega)$ by Lemma~\ref{lem:prime-order-decomposition}.
\begin{proof}
Choose an \'etale atlas $W\to\mathscr B'\times\mathscr C'$ with $W$ of finite type over $\overline{\mathbb F}_p$.
This morphism corresponds to a pair $(\mathcal B,\lambda_{\mathcal B})\in\mathscr B'(W)$
and a triple $(\mathcal C,\lambda_{\mathcal C},u_{\mathcal C})\in\mathscr C'(W)$.
Set $\mathcal I\coloneqq\underline{\operatorname{Isom}}^{-}_{W}((\ker\lambda_{\mathcal B},e_{\lambda_{\mathcal B}}),(\ker\lambda_{\mathcal C},e_{\lambda_{\mathcal C}}))$.
Let $\varphi\colon(\ker\lambda_{\mathcal B})_{\mathcal I}\xrightarrow{\sim}(\ker\lambda_{\mathcal C})_{\mathcal I}$ be the universal anti-isometry over $\mathcal I$.
Let $\Gamma_\varphi\subset(\mathcal B\times_W\mathcal C)_{\mathcal I}$ be the graph of $\varphi$.
Set $\mathcal A\coloneqq(\mathcal B\times_W\mathcal C)_{\mathcal I}/\Gamma_\varphi$ and let $q\colon(\mathcal B\times_W\mathcal C)_{\mathcal I}\to\mathcal A$ be the quotient map.
By \cite[(30)]{KaniHurwitz}, $\mathcal A$ is an abelian scheme over $\mathcal I$ with a principal polarization
$\lambda_{\mathcal A}$ satisfying $q^\vee\lambda_{\mathcal A}q=\lambda_{\mathcal B}\times\lambda_{\mathcal C}$.
The pair $(\mathcal A,\lambda_{\mathcal A})$ defines a classifying map $\alpha\colon\mathcal I\to\mathscr A_{g,1,1}$.
Let $\rho\colon\mathscr A_g\to\mathscr A_{g,1,1}$ be the finite \'etale morphism forgetting the level structure.

Choose $w\in W(\Omega)$ mapping to $\bigl((B_y,\lambda_{B_y}),(C_y,\lambda_{C_y},u_y|_{C_y})\bigr)$.
Let $\phi\colon H_y\to H_y$ be given by $\phi(x)=-x$.
By Lemma~\ref{lem:prime-order-decomposition} (ii), we have $(w,\phi)\in\mathcal I(\Omega)$ and a polarized isomorphism $\mathcal A_{(w,\phi)}=(B_y\times C_y)/\Gamma_\phi\cong A_y$,
where $\mathcal A_{(w,\phi)}$ is the pullback of $\mathcal A$ along $(w,\phi)$.
Thus $\overline{\rho\pi(Y)}\subseteq\overline{\alpha(\mathcal I)}$. The finiteness of $\rho\pi$ then gives
$$\dim Y=\dim\overline{\rho\pi(Y)}\leq\dim\overline{\alpha(\mathcal I)}\leq\dim\mathcal I
\leq\dim W+\max_{w\in W(\overline{\mathbb F}_p)}\dim\mathcal I_w.$$
Since $\dim W=\dim\mathscr B'+\dim\mathscr C'$, this gives the third bound.

To obtain the first bound, we estimate the dimensions of the fibers of $\mathcal I\to\mathscr C'$.
We omit the analogous proof of the second bound.
For $(C,\lambda_C,u_C)\in\mathscr C'(\overline{\mathbb F}_p)$, its fiber $\mathcal I_C$ is a scheme
that represents the functor sending an $\overline{\mathbb F}_p$-scheme $T$ to
$$
 \left\{(w,\phi,\theta)\ \middle|\
 \begin{array}{l}
 w\colon T\to W,\quad
 \phi\colon(\ker\lambda_{\mathcal B})_T\xrightarrow{\sim}
 (\ker\lambda_{\mathcal C})_T\text{ is an anti-isometry},\\
 \theta\colon (\mathcal C_w,\lambda_{\mathcal C_w},u_{\mathcal C_w})
 \xrightarrow{\sim}(C_T,(\lambda_C)_T,(u_C)_T)
 \end{array}\right\},
$$
where $(\mathcal C_w,\lambda_{\mathcal C_w},u_{\mathcal C_w})$ denotes the pullback of
$(\mathcal C,\lambda_{\mathcal C},u_{\mathcal C})$ along $w$.
We use the same notation for the pullback of $(\mathcal B,\lambda_{\mathcal B})$ along $w$.
Fix $(w,\phi,\theta)\in\mathcal I_C(\overline{\mathbb F}_p)$,
with $w\colon\operatorname{Spec}\overline{\mathbb F}_p\to W$.
It suffices to bound the dimension of $T_{(w,\phi,\theta)}\mathcal I_C$.
Put $(A,\lambda_A)=(\mathcal A_{(w,\phi)},(\lambda_{\mathcal A})_{(w,\phi)})$.
Then $A=(\mathcal B_w\times\mathcal C_w)/\Gamma_\phi$,
where $\Gamma_\phi$ is the pullback of $\Gamma_\varphi$ along $(w,\phi)$.

The projection $\mathcal I_C\to\mathcal I$ induces an injection
$T_{(w,\phi,\theta)}\mathcal I_C\allowbreak\hookrightarrow T_{(w,\phi)}\mathcal I$.
Indeed, it sends $(\widetilde w,\widetilde\phi,\widetilde\theta)\in\mathcal I_C(R)$ with
$(\widetilde w,\widetilde\phi,\widetilde\theta)\allowbreak|_{\varepsilon=0}=(w,\phi,\theta)$
to $(\widetilde w,\widetilde\phi)$, where $R=\overline{\mathbb F}_p[\varepsilon]$ is the ring of dual numbers.
For fixed $(\widetilde w,\widetilde\phi)$, the lift $\widetilde\theta$ of $\theta$ is unique by rigidity.
The map $\alpha$ also induces an injection
$T_{(w,\phi)}\mathcal I\hookrightarrow T_{(A,\lambda_A)}\mathscr A_{g,1,1}$.
It sends $(\widetilde w,\widetilde\phi)\in\mathcal I(R)$ with $(\widetilde w,\widetilde\phi)|_{\varepsilon=0}=(w,\phi)$
to $(\widetilde A,\lambda_{\widetilde A})=(\mathcal A_{(\widetilde w,\widetilde\phi)},(\lambda_{\mathcal A})_{(\widetilde w,\widetilde\phi)})$,
with $(\widetilde A,\lambda_{\widetilde A})|_{\varepsilon=0}\cong(A,\lambda_A)$.
If $(\widetilde A,\lambda_{\widetilde A})$ is trivial, i.e., if
$(\widetilde A,\lambda_{\widetilde A})\cong(A,\lambda_A)_R$, the composites
$\mathcal C_{\widetilde w}\hookrightarrow \widetilde A\to(A/\mathcal C_w)_R$ and
$(\mathcal C_w)_R\hookrightarrow \widetilde A\to \widetilde A/\mathcal C_{\widetilde w}$
both vanish by rigidity, so $\mathcal C_{\widetilde w}=(\mathcal C_w)_R$.
Similarly, $\mathcal B_{\widetilde w}=(\mathcal B_w)_R$.
Hence $\lambda_{\mathcal B_{\widetilde w}}=(\lambda_{\mathcal B_w})_R$ and
$\lambda_{\mathcal C_{\widetilde w}}=(\lambda_{\mathcal C_w})_R$.
Rigidity also gives $u_{\mathcal C_{\widetilde w}}=(u_{\mathcal C_w})_R$.
Since $W\to\mathscr B'\times\mathscr C'$ is an \'etale covering, we have $\widetilde w=w_R$.
The kernel of the addition map $\mathcal B_{\widetilde w}\times_R\mathcal C_{\widetilde w}\to\widetilde A$
is $\Gamma_{\widetilde\phi}=(\Gamma_\phi)_R$.
Thus $(\widetilde w,\widetilde\phi)=(w_R,\phi_R)$.

The Kodaira--Spencer map identifies $T_{(A,\lambda_A)}\mathscr A_{g,1,1}$ with
the space of symmetric maps $(\operatorname{Lie}A)^\vee\to\operatorname{Lie}(A^\vee)$
(see \cite[Chapter~III, \S9]{FaltingsChai}).
Under this identification, let $v\colon(\operatorname{Lie}A)^\vee\to\operatorname{Lie}(A^\vee)$ lie in the image of $T_{(w,\phi,\theta)}\mathcal I_C$.
Let $(\widetilde w,\widetilde\phi,\widetilde\theta)\in\mathcal I_C(R)$ correspond to $v$,
and let $i\colon C\hookrightarrow A$ be the embedding given by $(w,\phi,\theta)$.
Then $(\widetilde w,\widetilde\phi,\widetilde\theta)$ gives a lift $C_R\hookrightarrow\widetilde A$ of $i$.
It follows from functoriality of the Kodaira--Spencer map that $d(i^\vee)\circ v=0_C\circ(di)^\vee=0$,
where $0_C\colon(\operatorname{Lie}C)^\vee\to\operatorname{Lie}(C^\vee)$ is the zero map.
In particular, $\im v\subseteq\ker d(i^\vee)\cong\operatorname{Lie}\mathcal B_w$.
Since $\dim_{\overline{\mathbb F}_p}\operatorname{Lie}\mathcal B_w=b$, we have $\dim_{\overline{\mathbb F}_p} T_{(w,\phi,\theta)}\mathcal I_C\leq\frac{b(b+1)}{2}$, which gives the first bound.
\end{proof}

Let $\mathscr B_{b,\ell^h}^{\mathrm{ss}}$ and $\mathscr C_{c,\ell^h}^{0,\mathrm{ss}}$ denote the (reduced) supersingular loci
in $\mathscr B_{b,\ell^h}$ and $\mathscr C_{c,\ell^h}^0$, respectively.
In \S\ref{sec:ag-extra}, we apply Lemma~\ref{lem:fixed-c-gluing} with
$\mathscr B'=\mathscr B_{b,p^h}$ and $\mathscr C'=\mathscr C_{c,p^h}^0$.
In \S\ref{sec:ss-extra} and \S\ref{sec:completion}, we use certain locally closed substacks
$\mathscr B'\subseteq\mathscr B_{b,p^h}^{\mathrm{ss}}$ and $\mathscr C'\subseteq\mathscr C_{c,p^h}^{0,\mathrm{ss}}$.

\section{Numerical bounds}\label{sec:numerical-bounds}

Assume that $g\geq2$.
Recall that $(\mathcal X,\lambda_{\mathcal X})$ is the universal principally polarized abelian scheme over $\mathscr A_g=\mathscr A_{g,1,N}$ with $N\geq3$.
Let $Y$ be an integral locally closed subscheme of $\underline{\Aut}(\mathcal X,\lambda_{\mathcal X})$.
Write $Y^{\mathrm{ss}}=Y\times_{\mathscr A_g}\mathscr S_g$.
Let $u_Y\in\Aut_Y(\mathcal X_Y,\lambda_Y)$ be the automorphism corresponding to the inclusion $Y\hookrightarrow\underline{\Aut}(\mathcal X,\lambda_{\mathcal X})$,
where $(\mathcal X_Y,\lambda_Y)$ is the pullback of $(\mathcal X,\lambda_{\mathcal X})$ along $\pi|_Y\colon Y\to\mathscr A_g$.
Let $y$ be a geometric generic point of $Y$, and let $(A_y,\lambda_y,u_y)$ be the triple obtained by pulling back $\mathcal X_Y$, $\lambda_Y$, and $u_Y$ along $y$.

\subsection{The tame case}\label{sec:tame}

In this subsection, fix a prime $\ell\ne p$.

\begin{proposition}\label{prop:tame}
Assume that $u_y\ne\pm1$ and that either $\operatorname{ord}(u_y)=\ell$ or $u_y^2=-1$ with $p>2$. Then
$$
 \dim Y\leq 1+\frac{g(g-1)}{2},\qquad
 \dim Y^{\mathrm{ss}}\leq\left\lfloor\frac{(g-1)^2}{4}\right\rfloor.
$$
\end{proposition}

\begin{proof}
Let $P(T)=T^\ell-1$ if $\operatorname{ord}(u_y)=\ell$, and let $P(T)=T^2+1$ if $u_y^2=-1$.
Since $Y$ is integral and $\mathcal X_Y$ is flat and separated over $Y$, we have $P(u_Y)=0$.
Fix $x\in Y(\overline{\mathbb F}_p)$ and put $x'=\pi(x)$.
Let $(A_x,\lambda_x,u_x)$ be the pullback of $(\mathcal X_Y,\lambda_Y,u_Y)$ along $x$.
Then $T\mapsto u_x$ induces an action $\iota$ of $\mathcal O=\mathbb Z_p[T]/(P(T))$ on $A_x[p^\infty]$.
Give $\mathcal O$ the involution $T^*=T^{-1}$.
Since $u_x^\vee\lambda_xu_x=\lambda_x$, we have $\iota(a)^\vee\lambda_x=\lambda_x\iota(a^*)$ for every $a\in\mathcal O$.
The triple $(\mathcal O\otimes_{\mathbb Z_p}\mathbb Q_p,\mathcal O,*)$ is an unramified PEL datum of type (AC) in the sense of \cite[Definition~4.4]{Hamacher}.
By \cite[Proposition~4.13]{Hamacher} and \cite[Theorem~11.2]{ViehmannWedhorn}, there exists a PEL Shimura variety with hyperspecial level at $p$ and an $\overline{\mathbb F}_p$-point $z$ in the special fiber $\mathscr M$ of its integral model such that the $p$-divisible group at $z$ with its PEL structure is isomorphic to that of $(A_x,\lambda_x,u_x)$.

By the Serre--Tate theorem (cf.\ \cite[Proposition~2.9]{Hamacher}), the deformation ring of $(A_x,\lambda_x,u_x)$ is $\widehat{\mathcal O}_{\mathscr M,z}$.
Thus we have a natural ring homomorphism $\widehat{\mathcal O}_{\mathscr M,z}\longrightarrow\widehat{\mathcal O}_{Y,x}$.
Since the level $N$-structure outside $p$ lifts uniquely to deformations, the map $\widehat{\mathcal O}_{\mathscr A_g,x'}\to\widehat{\mathcal O}_{Y,x}$ induced by $\pi|_Y$ factors through this ring homomorphism.
As $\pi|_Y$ is unramified, $\widehat{\mathcal O}_{\mathscr A_g,x'}\to\widehat{\mathcal O}_{Y,x}$ is surjective, and hence so is $\widehat{\mathcal O}_{\mathscr M,z}\to\widehat{\mathcal O}_{Y,x}$.
By a result of Messing \cite[Lemma~II.4.16]{Messing} (cf.\ \cite[\S2.3]{Hamacher}), we can readily check that for $x\in Y^{\mathrm{ss}}(\overline{\mathbb F}_p)$ the composite
$\widehat{\mathcal O}_{\mathscr M,z}\to(\widehat{\mathcal O}_{Y^{\mathrm{ss}},x})_{\mathrm{red}}$
factors through $\widehat{\mathcal O}_{\mathscr M^{\mathrm{ss}},z}$.
Here $\mathscr M^{\mathrm{ss}}$ is the supersingular locus of $\mathscr M$.
Thus it suffices to estimate $\dim\mathscr M=\dim\widehat{\mathcal O}_{\mathscr M,z}$
and $\dim\mathscr M^{\mathrm{ss}}=\dim\widehat{\mathcal O}_{\mathscr M^{\mathrm{ss}},z}$.
Note that these dimensions are determined by $A_x[p^\infty]$ with the PEL structure.

If $P(T)=T^\ell-1$, we have $A_x[p^\infty]=\ker(u_x-1)\oplus\ker\Phi_\ell(u_x)$, with the induced PEL structure on each summand.
Put $b=\dim\ker(u_x-1)$ and $c=\dim\ker\Phi_\ell(u_x)$, so $b+c=g$.
If $\ell=2$, the PEL data for both summands are of Siegel type (case (IIC) in \cite[\S4.1]{Hamacher}).
Thus $\dim\mathscr M=\frac{b(b+1)}{2}+\frac{c(c+1)}{2}$.
If $\ell>2$, the PEL datum for $\ker(u_x-1)$ is of Siegel type, whereas that for $\ker\Phi_\ell(u_x)$ is a product of unitary PEL data (case (I) or (III) in \cite[\S4.1]{Hamacher}).
For each ring homomorphism $\tau\colon\mathcal O\to\overline{\mathbb F}_p$ with $\tau(T)\ne1$, define $\bar\tau$ by $\bar\tau(T)=\tau(T)^{-1}$.
We have $\dim\mathscr M=\frac{b(b+1)}{2}+\sum_\tau r_\tau s_\tau$, where the sum is over one representative from each pair $\{\tau,\bar\tau\}$ and the signatures $(r_\tau,s_\tau)$ satisfy $\sum_\tau(r_\tau+s_\tau)=c$ (see, for example, \cite[\S4.1.1]{GorenDeShalitFoliations}).
If $P(T)=T^2+1$, the PEL datum for $A_x[p^\infty]$ is of unitary type and $\dim\mathscr M=\sum_\tau r_\tau s_\tau$, with $\sum_\tau(r_\tau+s_\tau)=g$.

We have $\sum_\tau r_\tau s_\tau\leq\frac{g^2}{4}\leq 1+\frac{g(g-1)}{2}$.
This gives the required bound if $P(T)=T^2+1$ or if $P(T)=T^\ell-1$ with $\ell>2$ and $b=0$.
Since $\pi$ is unramified, the loci where $u_Y=1$ and $u_Y=-1$ are open in $Y$.
As $Y$ is irreducible and $u_y\ne\pm1$, we have $u_x\ne\pm1$.
Thus, if $P(T)=T^2-1$ or if $P(T)=T^\ell-1$ with $\ell>2$ and $b>0$, then $b,c>0$, since the natural map $\End(A_x)\to\End(A_x[p^\infty])$ is injective.
If $P(T)=T^2-1$, then $\dim\mathscr M=\frac{b(b+1)}{2}+\frac{c(c+1)}{2}$.
If $P(T)=T^\ell-1$ with $\ell>2$ and $b>0$, then $\sum_\tau r_\tau s_\tau\leq\frac{c(c+1)}{2}$, so $\dim\mathscr M\leq\frac{b(b+1)}{2}+\frac{c(c+1)}{2}$.
In both cases, $\frac{b(b+1)}{2}+\frac{c(c+1)}{2}=1+\frac{g(g-1)}{2}-(b-1)(c-1)\leq 1+\frac{g(g-1)}{2}$, as desired.

Now suppose that $A_x$ is supersingular.
If $P(T)=T^2+1$ or if $P(T)=T^\ell-1$ with $\ell>2$ and $b=0$, we have $\dim\mathscr M^{\mathrm{ss}}\leq\lfloor\frac12\sum_\tau r_\tau s_\tau\rfloor\leq\lfloor\frac{g^2}{8}\rfloor\leq\lfloor\frac{(g-1)^2}{4}\rfloor$ by \cite[Theorem~1.3~(1)]{Hamacher}.
If $P(T)=T^2-1$, then $\dim\mathscr M^{\mathrm{ss}}=\lfloor\frac{b^2}{4}\rfloor+\lfloor\frac{c^2}{4}\rfloor$.
If $P(T)=T^\ell-1$ with $\ell>2$ and $b>0$, then $\dim\mathscr M^{\mathrm{ss}}\leq\lfloor\frac{b^2}{4}\rfloor+\lfloor\frac12\sum_\tau r_\tau s_\tau\rfloor\leq\lfloor\frac{b^2}{4}\rfloor+\lfloor\frac{c^2}{4}\rfloor$.
In both cases, we have $\lfloor\frac{b^2}{4}\rfloor+\lfloor\frac{c^2}{4}\rfloor\leq\lfloor\frac{(g-1)^2}{4}\rfloor$, since $b,c>0$.
This completes the proof.
\end{proof}

\subsection{The locus $\mathscr A_g\setminus V$}\label{sec:ag-extra}

We first treat the following two wild cases.

\begin{lemma}\label{lem:quadratic-wild}
Assume that either $u_y^2=-1$ with $p=2$ or $\Phi_p(u_y)=0$ with $p>2$.
Then $\dim Y\leq 1+\frac{g(g-1)}{2}$.
\end{lemma}

\begin{proof}
For $x\in Y(\overline{\mathbb F}_p)$, put $x'=\pi(x)$.
Let $(A_x,\lambda_x,u_x)$ be the pullback of $(\mathcal X_Y,\lambda_Y,u_Y)$ along $x$.
Since $\pi|_Y$ is unramified, we regard $T_xY$ as a subspace of $T_{x'}\mathscr A_g$.
Let $du_Y\colon\operatorname{Lie}\mathcal X_Y\to\operatorname{Lie}\mathcal X_Y$ be the differential of $u_Y$ at the identity,
and put $t_Y=(du_Y)^\vee-1$.
Write $t_y$ and $t_x$ for its pullbacks along $y$ and $x$, respectively, so that $t_x=(du_x)^\vee-1$.
The assumption on $u_y$ gives $t_y^2=0$ if $p=2$ and $t_y^{p-1}=0$ if $p>2$.
Since $Y$ is integral, $t_Y$ is also nilpotent.
Let $R=\overline{\mathbb F}_p[\varepsilon]$ be the ring of dual numbers.

Suppose first that $t_y\ne 0$.
Then the nonvanishing locus of $t_Y$ is a nonempty open subset of $Y$,
so we may choose $x\in Y(\overline{\mathbb F}_p)$ with $t_x\ne 0$.
The Kodaira--Spencer map identifies $T_{x'}\mathscr A_g$ with
the space of symmetric maps $(\operatorname{Lie}A_x)^\vee\to\operatorname{Lie}(A_x^\vee)$.
Let $v\colon\operatorname{Spec}R\to Y$ be a tangent vector in $T_xY\subseteq T_{x'}\mathscr A_g$.
The pullback of $u_Y$ along $v$ restricts to $u_x$ at $\varepsilon=0$.
We also write $v$ for the corresponding symmetric map.
By functoriality of the Kodaira--Spencer map, $d(u_x^\vee)\circ v=v\circ(du_x)^\vee$.
Let $\beta\colon(\operatorname{Lie}A_x)^\vee\times(\operatorname{Lie}A_x)^\vee\to\overline{\mathbb F}_p$
be the symmetric bilinear form corresponding to the composite
$(d\lambda_x)^{-1}\circ v\colon(\operatorname{Lie}A_x)^\vee\to\operatorname{Lie}A_x$.
Since $u_x$ preserves $\lambda_x$, this identity gives
$\beta((1+t_x)\xi,(1+t_x)\eta)=\beta(\xi,\eta)$ for all $\xi,\eta\in(\operatorname{Lie}A_x)^\vee$.
Choose $\xi$ with $t_x\xi\ne0$. Since $t_x$ is nilpotent, $t_x\xi$ and $(1+t_x)\xi$ are linearly independent.
Choose a basis $\xi_1,\ldots,\xi_g$ of $(\operatorname{Lie}A_x)^\vee$ with $\xi_1=(1+t_x)\xi$ and $\xi_2=t_x\xi$.
Then we have
$$
 \beta(\xi_2,\xi_j)+\beta(\xi_1,t_x\xi_j)=\beta((1+t_x)\xi,(1+t_x)\xi_j)-\beta(\xi,\xi_j)=0\qquad (j=2,\ldots,g).
$$
Hence
$\dim Y\leq\dim_{\overline{\mathbb F}_p} T_xY\leq\frac{g(g+1)}{2}-(g-1)=1+\frac{g(g-1)}{2}$.

Suppose now that $t_y=0$. Then $t_Y=0$ since $Y$ is integral, so $(du_Y)^\vee=1$ and $d(u_Y-1)=0$.
By the Cartier isomorphism in degree~$0$ (see \cite[Theorem~(7.2)]{KatzNilpotentConnections}),
$u_Y-1$ factors through the relative Frobenius $\mathcal X_Y\to F_Y^*\mathcal X_Y$,
where $F_Y$ is the absolute Frobenius of $Y$ and $F_Y^*\mathcal X_Y$ denotes the pullback of $\mathcal X_Y$ along $F_Y$.
If $p=2$, the identity $[2]=u_y(u_y-1)^2$ gives $\deg(u_y-1)=2^g$.
If $p>2$, then $\deg(u_y-1)=p^{\frac{2g}{p-1}}\leq p^g$ by Lemma~\ref{lem:cyclotomic-degree}.
The relative Frobenius of $A_y$ has degree $p^g$, so the induced homomorphism restricts to an isomorphism
$F_U^*\mathcal X_U\to\mathcal X_U$ over a dense open subset $U\subseteq Y$,
where $\mathcal X_U=\mathcal X_Y\times_Y U$ and $F_U$ is the absolute Frobenius of $U$.
Choose $x\in U(\overline{\mathbb F}_p)$.
For a tangent vector $v\colon\operatorname{Spec}R\to U$ in $T_xY$, we obtain $F_U\circ v$ by composing
the structure morphism $\operatorname{Spec}R\to\operatorname{Spec}\overline{\mathbb F}_p$ with $F_U\circ x$, since $\varepsilon^p=0$.
The isomorphism $F_U^*\mathcal X_U\xrightarrow{\sim}\mathcal X_U$ thus gives $v^*\mathcal X_U\cong(F_U\circ v)^*\mathcal X_U\cong\bigl((F_U\circ x)^*\mathcal X_U\bigr)_R\cong(A_x)_R$.
The polarization and the prime-to-$p$ level structure lift uniquely, so the image of $v$
in $T_{x'}\mathscr A_g$ is zero. Hence $\dim Y=0$.
This completes the proof.
\end{proof}

\begin{theorem}\label{thm:main-ambient}
Assume that $g\geq2$. Then
$$
 \dim(\mathscr A_g\setminus V)=1+\frac{g(g-1)}{2},
 \qquad
 \operatorname{codim}_{\mathscr A_g}(\mathscr A_g\setminus V)=g-1.
$$
\end{theorem}

\begin{proof}
Since the product morphism $\mathscr A_1\times\mathscr A_{g-1}\to\mathscr A_g$ is finite, its image in $\mathscr A_g\setminus V$ has dimension $1+\frac{g(g-1)}{2}$.
Thus it suffices to prove that $\dim(\mathscr A_g\setminus V)\leq1+\frac{g(g-1)}{2}$.
By Lemma~\ref{lem:reduction} and the finiteness of $\pi$, this bound follows if we show that $\dim Y\leq1+\frac{g(g-1)}{2}$ when $u_y\ne\pm1$ and either $u_y$ has prime order or $u_y^2=-1$.

If $\operatorname{ord}(u_y)=\ell$ for a prime $\ell\ne p$, or if $p>2$ and $u_y^2=-1$, then $\dim Y\leq1+\frac{g(g-1)}{2}$ by Proposition~\ref{prop:tame}.
If $p=2$ and $u_y^2=-1$, then $\dim Y\leq1+\frac{g(g-1)}{2}$ by Lemma~\ref{lem:quadratic-wild}.
We may therefore assume that $\operatorname{ord}(u_y)=p$. Take $B_y,C_y,b,c,h$ as in Lemma~\ref{lem:fixed-c-gluing}.
Then $b+c=g$ and $c>0$. If $b=0$, then $\Phi_p(u_y)=0$, so $p>2$ and $\dim Y\leq1+\frac{g(g-1)}{2}$ by Lemma~\ref{lem:quadratic-wild}.
The only remaining case is $\operatorname{ord}(u_y)=p$ with $b>0$. The first bound in Lemma~\ref{lem:fixed-c-gluing} for
$\mathscr B'=\mathscr B_{b,p^h}$ and $\mathscr C'=\mathscr C_{c,p^h}^0$ gives
$\dim Y\leq\frac{b(b+1)}{2}+\dim\mathscr C_{c,p^h}^0$.
Since $\mathscr C_{c,p^h}^0\to\mathscr A_{c,p^h,1}$ is finite and
$\dim\mathscr A_{c,p^h,1}=\frac{c(c+1)}{2}$ by \cite[Theorem~3.1]{NormanOort}, we obtain
$$
 \dim Y\leq\frac{b(b+1)}{2}+\frac{c(c+1)}{2}=1+\frac{g(g-1)}{2}-(b-1)(c-1)\leq1+\frac{g(g-1)}{2}.
$$
This finishes the proof.
\end{proof}

\subsection{The locus $\mathscr S_g\setminus V$}\label{sec:ss-extra}

We use the following lemma in the proof of Lemma~\ref{lem:small-pol-ss}.

\begin{lemma}\label{lem:semilinear-stable-subspaces}
Let $W$ be a finite-dimensional vector space over an algebraically closed
field $k$ of characteristic $p>0$, and let $F\colon W\to W$ be a nilpotent
Frobenius-semilinear operator. For each $i\geq 1$, let $a_i$ be the number
of Jordan blocks of $F$ of size at least $i$.
Fix an integer $h$ with $0\leq h\leq\dim_k W$ and a nonincreasing sequence
$(r_i)_{i\geq 1}$ of nonnegative integers such that
$\sum_{i\geq 1}r_i=h$ and $r_i\leq a_i$ for every $i\geq 1$.
Let $J_{(r_i)}\subseteq\operatorname{Gr}_k(h,W)$ be the locally closed
subscheme parametrizing the $F$-stable subspaces $E\subseteq W$ for which
$F|_E$ has exactly $r_i$ Jordan blocks of size at least $i$ for every
$i\geq 1$. Then
$
\dim J_{(r_i)}\leq\sum_{i\geq 1}r_i(a_i-r_i).
$
\end{lemma}

\begin{proof}
The proof is the same as in \cite[Proposition~6 (2)]{DedieuManivel22}, with a Frobenius-semilinear operator in place of a linear one.
\end{proof}

Recall that $\mathbb D$ denotes the covariant Dieudonn\'e functor and that
$\mathbf{F}$ and $\mathbf{V}$ denote Frobenius and Verschiebung on Dieudonn\'e modules.
The moduli stack $\mathscr B_{b,p^h}^{\mathrm{ss}}$ parametrizes
polarized supersingular abelian varieties $(B,\lambda_B)$ of dimension $b$ with $\deg(\lambda_B)=p^{2h}$ and $\ker\lambda_B\subset B[p]$.
The moduli stack $\mathscr C_{c,p^h}^{0,\mathrm{ss}}$ parametrizes
polarized supersingular abelian varieties $(C,\lambda_C)$ of dimension $c$ with $\deg(\lambda_C)=p^{2h}$ and $\ker\lambda_C\subset C[p]$,
together with $u\in\Aut(C,\lambda_C)$ satisfying $\Phi_p(u)=0$ and $u|_{\ker\lambda_C}=1$.

Write $d_n=\lfloor\frac{n^2}{4}\rfloor$.
For $0\leq h\leq b$, put $d_{b,h}=d_b+\min\{\lfloor\frac{h(b-h)}{4}\rfloor,h(h-1)\}$.
Let $\mathscr B_{b,p^h}^{(m)}\subseteq\mathscr B_{b,p^h}^{\mathrm{ss}}$ (resp.~$\mathscr C_{b,p^h}^{(m)}\subseteq\mathscr C_{b,p^h}^{0,\mathrm{ss}}$)
be the locally closed substack parametrizing $(B,\lambda_B)$ with $\dim\operatorname{Lie}(\ker\lambda_B)=m$
(resp.~$(C,\lambda_C,u_C)$ with $\dim\operatorname{Lie}(\ker\lambda_C)=m$).

\begin{lemma}\label{lem:small-pol-ss}\label{lem:fixed-factor}
If $\mathscr B_{b,p^h}^{(m)}\ne\varnothing$, then $h\leq m\leq\min(2h,b)$ and
$$
 \dim\mathscr C_{b,p^h}^{(m)}\leq\dim\mathscr B_{b,p^h}^{(m)}\leq d^m_{b,h}\coloneqq \min\{d_{b,h}-\frac{(m-h)(m-h+1)}{2},\,d_{b,b-h}\}.
$$
As a consequence, $\dim\mathscr B_{b,p^h}^{\mathrm{ss}}\leq d_b+h(b-h)$.
\end{lemma}

In this subsection, we only need the latter bound.

\begin{proof}
The morphism $\mathscr C_{b,p^h}^{(m)}\to\mathscr B_{b,p^h}^{(m)}$ that forgets $u_C$ is finite, so $\dim\mathscr C_{b,p^h}^{(m)}\leq\dim\mathscr B_{b,p^h}^{(m)}$.
Let $\Omega\supseteq\overline{\mathbb F}_p$ be an algebraically closed field and fix
$(B,\lambda_B)\in\mathscr B_{b,p^h}^{(m)}(\Omega)$.
Let $\mathbf F_B$ and $\mathbf V_B$ denote Frobenius and Verschiebung on $\mathbb D(\ker\lambda_B)$.
We have $\operatorname{im} \mathbf V_B\subseteq\ker \mathbf F_B=(\operatorname{im} \mathbf V_B)^\perp$,
where ${}^\perp$ is taken with respect to the perfect pairing induced by $e_{\lambda_B}$.
Since $\dim_\Omega\ker \mathbf V_B=m$, the isotropic subspace $\operatorname{im} \mathbf V_B$
has dimension $2h-m\leq h$.
Thus $h\leq m\leq 2h$, and the inclusion
$\operatorname{Lie}(\ker\lambda_B)\subseteq\operatorname{Lie} B$ gives $m\leq b$.
We have $d^m_{b,h}\leq d_{b,h}\leq d_b+\lfloor\frac{h(b-h)}{4}\rfloor\leq d_b+h(b-h)$ for every $m$.
Thus, since $\dim\mathscr B_{b,p^h}^{\mathrm{ss}}=\max_m\dim\mathscr B_{b,p^h}^{(m)}$,
it remains to prove $\dim\mathscr B_{b,p^h}^{(m)}\leq d^m_{b,h}$.

Let $x\in|\mathscr B_{b,p^h}^{(m)}|$ be the point represented by
$(B,\lambda_B)$, and let $k_B$ be the algebraic closure of $\kappa(x)$
in $\Omega$.
By Lemma~\ref{lem:principally-polarized-quotient},
the pairing on $\mathbb D(\ker\lambda_B)$ induced
by $e_{\lambda_B}$ is alternating.
Since $\ker\mathbf F_B=(\im\mathbf V_B)^\perp$,
it induces a perfect alternating pairing on
$\ker\mathbf F_B/\im\mathbf V_B$.
Consider the Lagrangian Grassmannian of $\ker\mathbf{F}_B/\im\mathbf{V}_B$ over $k_B$.
Since $\dim_\Omega\ker\mathbf{F}_B=m$ and $\dim_\Omega\im\mathbf{V}_B=2h-m$, this Grassmannian has dimension $\frac{(m-h)(m-h+1)}{2}$.
Enlarge $\Omega$ if necessary and take an $\Omega$-point of this Grassmannian lying over its generic point.
By the proof of Lemma~\ref{lem:principally-polarized-quotient}(i),
the inverse image in $\ker\mathbf F_B$ of the chosen Lagrangian
is $\mathbb D(K)$ for a subgroup scheme $K\subseteq\ker\lambda_B$
over $\Omega$.
Let $q\colon B\to D:=B/K$ be the quotient map.
By Lemma~\ref{lem:principally-polarized-quotient} (ii), $D$ has a principal polarization $\lambda_D$ with $\lambda_B=q^\vee\lambda_Dq$,
and $L=\ker(q^\vee\lambda_D)\subseteq D[p]$ has rank $p^h$ and is killed by the relative Frobenius $D\to D^{(p)}$.

Choose a level $N$ structure on $(D,\lambda_D)$ and let $k$ be the algebraic closure in $\Omega$ of the residue field of the resulting point of $\mathscr S_b$.
Then $(D,\lambda_D)$ is defined over $k$.
Since the relative Frobenius kills $L$, it follows from \cite[Exp.~VII$_{\mathrm A}$, 7.5]{SGA3I}
that the subgroup $L\subseteq D$ is determined by the $h$-dimensional subspace $\operatorname{Lie}L\subseteq\operatorname{Lie}D$,
which is stable under the $p$-operation on $\operatorname{Lie}D$.
The subspace $\operatorname{Lie}L$ defines a point of the Grassmannian over $k$ of $h$-dimensional subspaces of $\operatorname{Lie}D$.
Let $k'$ be the algebraic closure in $\Omega$ of the residue field of this point.
Then $L\subseteq D$ is defined over $k'$.

Applying Lemma~\ref{lem:principally-polarized-quotient}(iii) over $k'$
to $(D,\lambda_D,L)$, we obtain a triple $(B',\lambda_{B'},K')$ over $k'$.
By the uniqueness in the same lemma over $\Omega$, its base change to
$\Omega$ is isomorphic to $(B,\lambda_B,K)$.
In particular, $k_B\subseteq k'$, so $(B,\lambda_B)$ is defined over $k'$.
Note that the isomorphism $(B',\lambda_{B'})\xrightarrow{\sim}(B,\lambda_B)$ over $\Omega$ is defined over $k'$
by Chow's rigidity theorem (cf.\ \cite[Theorem~3.19]{ConradChowTrace}).
Thus $K$ is defined over $k'$, and
$k'$ contains the residue field of the generic point of the Lagrangian Grassmannian of $\ker\mathbf{F}_B/\im\mathbf{V}_B$.
We obtain
$$
\operatorname{trdeg}_{\overline{\mathbb F}_p}k'
=\operatorname{trdeg}_{\overline{\mathbb F}_p}k_B+\operatorname{trdeg}_{k_B}k'
\geq\operatorname{trdeg}_{\overline{\mathbb F}_p}k_B+\frac{(m-h)(m-h+1)}{2}.
$$
Thus we want to show that $\operatorname{trdeg}_{\overline{\mathbb F}_p}k'\leq d_{b,h}$.

We bound the two terms in $\operatorname{trdeg}_{\overline{\mathbb F}_p}k'=\operatorname{trdeg}_{\overline{\mathbb F}_p}k+\operatorname{trdeg}_k k'$ separately.
First, put $a=a(D)$, where $a(D)=\dim_k\Hom_k(\alpha_p,D[p])$ is the $a$-number of $D$
and $\alpha_p=\ker(F\colon\mathbb G_a\to\mathbb G_a)$ with $F(x)=x^p$.
By \cite[Theorem~3.15 (1)]{Harashita04}, the stratum of $\mathscr S_b$ with $a$-number $a=a(D)$ has dimension at most $d_b-d_a$,
so $\operatorname{trdeg}_{\overline{\mathbb F}_p}k\leq d_b-d_a$.

Let $\mathbf F_D$ and $\mathbf V_D$ denote Frobenius and Verschiebung on $\mathbb D(D[p])$.
Since $\operatorname{rank}L=p^h$ and $\mathbf V_D\mathbb D(L)=0$,
$\mathbb D(L)$ is an $h$-dimensional subspace of $(\ker\mathbf V_D)\otimes_k k'\subseteq\mathbb D(D[p])\otimes_k k'$.
Thus $\mathbb D(L)$ defines a $k'$-point of the Grassmannian $\operatorname{Gr}_k(h,\ker\mathbf V_D)$.
Under the identification $\ker\mathbf{V}_D\cong(\operatorname{Lie}D)^{(p)}$,
the subspace $\mathbb D(L)$ corresponds to $(\operatorname{Lie}L)^{(p)}$.
Since $k$ is perfect, the algebraic closure in $\Omega$ of the residue field of the $k'$-point corresponding to $\mathbb D(L)$ is $k'$.
Write $a_i$ (resp.\ $r_i$) for the number of Jordan blocks of size $\geq i$ of the nilpotent $\mathbf F_D$
on $\ker\mathbf V_D=\im\mathbf F_D$ (resp.\ on $\mathbb D(L)$).
Then $a_1=a$, $\sum_i a_i=b$, $\sum_i r_i=h$, and $a_i\geq r_i$.
Let $J_{(r_i)}\subset \operatorname{Gr}_k(h,\ker\mathbf V_D)$ be the locally closed subscheme parametrizing $\mathbf F_D$-stable subspaces of Jordan type $(r_i)$.
By Lemma~\ref{lem:semilinear-stable-subspaces}, we have
$\operatorname{trdeg}_k k'\leq\dim J_{(r_i)}\leq\sum_i r_i(a_i-r_i)$.

Since $r_i$ and $a_i-r_i$ are nonnegative integers with sum $a_i\leq a$,
we have $r_i(a_i-r_i)\leq d_a$. By Cauchy--Schwarz and the arithmetic--geometric mean inequality,
$$
 \sum_i r_i(a_i-r_i)
 \leq \sqrt{d_a}\sum_i\sqrt{r_i(a_i-r_i)}
 \leq \sqrt{d_a h(b-h)}
 \leq d_a+\frac{h(b-h)}{4}.
$$
Thus $\operatorname{trdeg}_{\overline{\mathbb F}_p}k'\leq d_b+\lfloor\frac{h(b-h)}{4}\rfloor$.
Also, $\sum_i r_i(a_i-r_i)\leq h(a-1)$ since $a_i-r_i\leq a-1$ whenever $r_i>0$.
Hence
$$
 \operatorname{trdeg}_{\overline{\mathbb F}_p}k'
 \leq d_b+h(a-1)-d_a
 =d_b+h(h-1)-\left\lfloor\frac{(a-2h)^2}{4}\right\rfloor
 \leq d_b+h(h-1).
$$
The two bounds give $\operatorname{trdeg}_{\overline{\mathbb F}_p}k'\leq d_{b,h}$.

Since $(B,\lambda_B)$ was arbitrary, we obtain $\dim\mathscr B_{b,p^h}^{(m)}\leq d_{b,h}-\frac{(m-h)(m-h+1)}{2}$.
In particular, $\dim\mathscr B_{b,p^h}^{\mathrm{ss}}\leq d_{b,h}$ for every $h$.
The involution $(B,\lambda_B)\mapsto(B^\vee,p\lambda_B^{-1})$
identifies $\mathscr B_{b,p^h}^{\mathrm{ss}}$ with $\mathscr B_{b,p^{b-h}}^{\mathrm{ss}}$.
Hence $\dim\mathscr B_{b,p^h}^{(m)}\leq\dim\mathscr B_{b,p^{b-h}}^{\mathrm{ss}}\leq d_{b,b-h}$.
The two bounds give $\dim\mathscr B_{b,p^h}^{(m)}\leq d^m_{b,h}$.
\end{proof}

For a field $k$ of characteristic $p$, we write $\mathbf{W}(k)$ for its ring of Witt vectors.

\begin{lemma}\label{lem:wild-c}
Assume $p>2$.
\begin{enumerate}[(i)]
\item For $r\ge1$ and $h\ge0$, we have
$\dim\mathscr C_{\frac{(p-1)r}{2},p^h}^{0,\mathrm{ss}}\le \frac{p-1}{2}d_r$.
\item Suppose that $p=3$. If $c=2c'+1\geq3$, then $\dim\mathscr C_{c,1}^{0,\mathrm{ss}}\leq\frac{c'(c'+1)}{2}$.
For $2\leq m\leq4$, we have $\dim\mathscr C_{4,p^2}^{(m)}\leq4-m$. In particular, $\dim\mathscr C_{4,p^2}^{0,\mathrm{ss}}\leq2$.
\end{enumerate}
\end{lemma}

In this subsection, we only need (i).

\begin{proof}
Put $c=\frac{(p-1)r}{2}$. Let $\Omega\supseteq\overline{\mathbb F}_p$ be an algebraically closed field and fix
$(C,\lambda_C,u)\in\mathscr C_{c,p^h}^{0,\mathrm{ss}}(\Omega)$.
Put $M=\mathbb D(C[p^\infty])$.
Fix a primitive \(p\)-th root of unity \(\zeta_p\in\overline{\mathbf Q}_p\) and put \(\varpi=\zeta_p-1\).
Since $\Phi_p(u)=0$, we let $\varpi$ act on $M$ via $u-1$.
Write $\mathbf{W}(\Omega)[\varpi]=\mathbf{W}(\Omega)\otimes_{\mathbb Z_p}\mathbb Z_p[\varpi]$.
The ring $\mathbf{W}(\Omega)[\varpi]$ is a discrete valuation ring with uniformizer $\varpi$.
Since $M$ is free over $\mathbf{W}(\Omega)$, it is free of rank $r$ over $\mathbf{W}(\Omega)[\varpi]$.
Put $N=M[p^{-1}]$, $\breve{\mathbb Z}_p=\mathbf{W}(\overline{\mathbb F}_p)$ and $\breve{\mathbb Q}_p=\breve{\mathbb Z}_p[p^{-1}]$.
Take $N_0=\breve{\mathbb Q}_p^{2c}$,
with Frobenius given on the standard basis by $\mathbf{F}(e_{2i-1})=e_{2i}$ and
$\mathbf{F}(e_{2i})=pe_{2i-1}$.
We may identify $N$
with $N_0\otimes_{\breve{\mathbb Q}_p}
\mathbf W(\Omega)[p^{-1}]$ as an isocrystal.
Note that in this basis, $\mathbf F^2=p\sigma^2$, where $\sigma$ is the Witt vector Frobenius.
The action of $\varpi$ on $N$ descends to $N_0$ since it commutes with $\mathbf{F}$.
Thus $N_0$ is a vector space over
$\breve{\mathbb Q}_p\otimes_{\mathbb Q_p}\mathbb Q_p(\varpi)\cong\breve{\mathbb Q}_p(\varpi)$.
Choose a $\breve{\mathbb Q}_p(\varpi)$-linear isomorphism $N_0\cong\breve{\mathbb Q}_p(\varpi)^r$.

Via $N\cong\mathbf{W}(\Omega)[\varpi][p^{-1}]^r$, the lattice $M$ defines
an $\Omega$-point of the Witt vector affine Grassmannian for $\GL_{r,\mathbb Q_p(\varpi)}$.
Let $k$ be the algebraic closure in $\Omega$ of the residue field of the point represented by $M$. Then $C[p^\infty]$ is defined over $k$.
By \cite[Lemma~27 (a)]{YuDieudonne} for $c\geq2$ and \cite[Theorem~V.4.1 (c)]{SilvermanAEC} for $c=1$,
there are only finitely many isomorphism classes of abelian varieties $A$ over $\Omega$ with $A[p^\infty]\cong C[p^\infty]$.
Moreover, for each such $A$, there are only finitely many
isomorphism classes of polarizations of degree $p^{2h}$
on $A$ by \cite[Theorem~18.1]{MilneAV}.
Thus the locus of such $(A,\lambda_A)$ in $\mathscr A_{c,p^h,1}$ over $k$
is closed (cf.\ \cite[Theorem~(2.2)]{OortFoliations}) and has dimension zero.
It follows that $(C,\lambda_C)$ is defined over $k$, and so is $(C,\lambda_C,u)$
by Chow's rigidity theorem.
The closure of the point $(C,\lambda_C,u)$ therefore has dimension at most $\operatorname{trdeg}_{\overline{\mathbb F}_p}k$.
Since $(C,\lambda_C,u)$ was arbitrary, it suffices to bound $\operatorname{trdeg}_{\overline{\mathbb F}_p}k$.

The inclusions $\varpi^{p-1}M=pM\subseteq\mathbf{F}M\subseteq M$ give $0\leq\mu(i)\leq p-1$ for the dominant relative position $\mu=(\mu(1),\ldots,\mu(r))\in\mathbb Z^r$ of $M$ and $\mathbf{F}M$.
For (i), the point represented by $M$ lies in the affine Deligne--Lusztig variety $X_\mu(\mathbf{F})$ for $\GL_r$ over $\mathbb Q_p(\varpi)$.
Let $\rho=\frac{1}{2}(r-1,r-3,\ldots,1-r)$ be the half-sum of the positive roots of $\GL_r$. Since $C$ is supersingular, the Newton point of $\mathbf{F}$ is $\bigl(\frac{p-1}{2},\ldots,\frac{p-1}{2}\bigr)$ with respect to the valuation on $\breve{\mathbb Q}_p(\varpi)$ normalized by $\operatorname{val}(\varpi)=1$.
Thus the dimension formula in \cite[Theorem~2.15.1]{GHKR06} and \cite[Theorem~3.1]{Zhu17} gives
$$
 \operatorname{trdeg}_{\overline{\mathbb F}_p}k\leq\dim X_\mu(\mathbf{F})\leq\langle\rho,\mu\rangle
 \leq \frac{p-1}{2}\sum_{i=1}^{\lfloor\frac{r}{2}\rfloor}(r+1-2i)=\frac{p-1}{2}\left\lfloor\frac{r^2}{4}\right\rfloor.
$$
This proves (i).

For (ii), we now take $p=3$, so $r=c$. Assume that $h=0$ and $c=2c'+1\geq3$, or that $(c,h)=(4,2)$.
Let $\langle\, ,\,\rangle\colon N\times N\to\mathbf W(\Omega)[p^{-1}]$ be the alternating form induced by $\lambda_C$.
Define the Hermitian form $\psi\colon N\times N\to\mathbf W(\Omega)[\varpi][p^{-1}]$ by
$\psi(x,y)=\langle(\varpi-\bar\varpi)x,y\rangle+(\varpi-\bar\varpi)\langle x,y\rangle$,
where $\bar\varpi=\zeta_p^{-1}-1$.
The identity $\langle\mathbf Fx,\mathbf Fy\rangle=p\,\sigma(\langle x,y\rangle)$ shows that the matrix $(\langle e_i,e_j\rangle)_{1\leq i,j\leq 2c}$ is fixed by $\sigma^2$.
Thus the two forms restrict to $\langle\, ,\,\rangle\colon N_0\times N_0\to\breve{\mathbb Q}_p$ and
$\psi\colon N_0\times N_0\to\breve{\mathbb Q}_p(\varpi)$.
Since the norm $\breve{\mathbb Q}_p(\varpi)^\times\to\breve{\mathbb Q}_p^\times$ is surjective,
$\psi$ is split in the sense of \cite[\S1.b.1]{PRUnitary} (cf.\ \cite[Theorem~6.32 (ii)]{HouFiniteFields}).
Choose a basis $f_1,\ldots,f_c$ of $N_0$ over $\breve{\mathbb Q}_p(\varpi)$ with $\psi(f_i,f_{c-j+1})=\delta_{ij}$ for $1\leq i,j\leq c$.
Set $\Lambda_i=\operatorname{span}_{\breve{\mathbb Z}_p[\varpi]}\{\varpi^{-1}f_1,\ldots,\varpi^{-1}f_i,f_{i+1},\ldots,f_c\}$
for $i=0,2$.

Let $G$ be the quasi-split unitary similitude group in $c$ variables for $\mathbb Q_p(\varpi)/\mathbb Q_p$.
Then $G_{\breve{\mathbb Q}_p}\cong\operatorname{GU}(N_0,\psi)$.
As in \cite[\S1.b.2]{PRUnitary}, the Hermitian dual $M^\#\coloneqq\{x\in N\mid\psi(x,M)\subseteq\mathbf{W}(\Omega)[\varpi]\}$ is also the dual of $M$ for $\langle\, ,\,\rangle$.
The quotient $M^\#/M\cong\mathbb D(\ker\lambda_C)$ has length $2h$, so $M^\#=M$ if $h=0$.
Since $u-1$ kills $\ker\lambda_C$, we have $M^\#\subseteq\varpi^{-1}M$.
As $\varpi^{-1}M/M$ has length $c$, we have $M^\#=\varpi^{-1}M$ if $(c,h)=(4,2)$.
We have $\Lambda_0^\#=\Lambda_0$, and $\Lambda_2^\#=\varpi\Lambda_2$ when $c=4$.
By \cite[Theorem~8]{CruickshankQuinlanSzechtman18}, there exists $\gamma\in G(\mathbf W(\Omega)[p^{-1}])$ such that
$M=\gamma(\Lambda_0\otimes_{\breve{\mathbb Z}_p}\mathbf W(\Omega))$ if $h=0$ and
$M=\gamma(\varpi\Lambda_2\otimes_{\breve{\mathbb Z}_p}\mathbf W(\Omega))$ if $(c,h)=(4,2)$.
Let $P$ be the stabilizer in $G(\breve{\mathbb Q}_p)$ ($\subseteq\GL_c(\breve{\mathbb Q}_p(\varpi))$) of $\Lambda_0$ if $h=0$
and of $\Lambda_2$ if $(c,h)=(4,2)$.
Under our assumptions on $c$ and $h$, it follows from \cite[\S1.b.3]{PRUnitary} that $P$ is a special maximal parahoric subgroup.

Let $\mathcal P$ be the parahoric model of $G$ over $\mathbb Z_p$ with $\mathcal P(\breve{\mathbb Z}_p)=P$.
We have the following injection on $\Omega$-points with the basis $f_1,\ldots,f_c$ if $h=0$ and the basis $\varpi^{-1}f_1,\varpi^{-1}f_2,f_3,f_4$ if $(c,h)=(4,2)$:
$$
\begin{gathered}
 G(\mathbf W(\Omega)[p^{-1}])/\mathcal P(\mathbf W(\Omega))
 \hookrightarrow
 \GL_c(\mathbf W(\Omega)[\varpi][p^{-1}])/\GL_c(\mathbf W(\Omega)[\varpi]),\\
 \gamma\mathcal P(\mathbf W(\Omega))\longmapsto\gamma\GL_c(\mathbf W(\Omega)[\varpi]).
\end{gathered}
$$
The $\Omega$-point corresponding to $M$ lies in the image of this map.
When we regard $M$ as a point of the Witt vector partial affine flag variety $LG/L^+\mathcal P$ via this map,
the algebraic closure of its residue field in $\Omega$ is again $k$.

The Cartan decompositions give the bijections
$$
\begin{gathered}
 \mathcal P(\mathbf W(\Omega))\backslash G(\mathbf W(\Omega)[p^{-1}])/\mathcal P(\mathbf W(\Omega))
 \xrightarrow{\sim} (\mathbb Z_{\geq0}^{\lfloor\frac{c}{2}\rfloor})_+\oplus\mathbb Z,\\
 \GL_c(\mathbf W(\Omega)[\varpi])\backslash
 \GL_c(\mathbf W(\Omega)[\varpi][p^{-1}])/\GL_c(\mathbf W(\Omega)[\varpi])
 \xrightarrow{\sim} \mathbb Z^c_+.
\end{gathered}
$$
Here $(\mathbb Z_{\geq0}^{\lfloor\frac{c}{2}\rfloor})_+$ (resp.\ $\mathbb Z^c_+$) is the subset of $\mathbb Z_{\geq0}^{\lfloor\frac{c}{2}\rfloor}$ (resp.\ $\mathbb Z^c$) consisting of weakly decreasing tuples.
Let $\mu_G$ and $\mu$ be the relative positions of $M$ and $\mathbf FM$ in $G$ and $\GL_c$, respectively, as given by these bijections.
Since $0\leq\mu(i)\leq2$ and $M/\mathbf{F}M$ has length $c$,
we have $\mu=(2^s,1^{c-2s},0^s)$ for some $0\leq s\leq\lfloor\frac{c}{2}\rfloor$.
The inclusion $G(\mathbf W(\Omega)[p^{-1}])\hookrightarrow\GL_c(\mathbf W(\Omega)[\varpi][p^{-1}])$ induces
$$
\begin{gathered}
 (\mathbb Z_{\geq0}^{\lfloor\frac{c}{2}\rfloor})_+\oplus\mathbb Z\hookrightarrow\mathbb Z^c_+,\\
 (a_1,\ldots,a_{\lfloor\frac{c}{2}\rfloor};d)
 \longmapsto
 \begin{cases}
  (d+a_1,\ldots,d+a_{\lfloor\frac{c}{2}\rfloor},d-a_{\lfloor\frac{c}{2}\rfloor},\ldots,d-a_1), & \text{if $c$ is even},\\
  (d+a_1,\ldots,d+a_{\lfloor\frac{c}{2}\rfloor},d,d-a_{\lfloor\frac{c}{2}\rfloor},\ldots,d-a_1), & \text{if $c$ is odd}.
 \end{cases}
\end{gathered}
$$
Thus $\mu_G=(1^s,0^{\lfloor\frac{c}{2}\rfloor-s};1)$.

The point represented by $M$ lies in the affine Deligne--Lusztig variety $X_{\mu_G}(\mathbf{F})$ for $G$ over $\mathbb Q_p$.
Since $C$ is supersingular, the Newton point of $\mathbf{F}$ for $G$ is the central point
$\bigl(0^{\lfloor\frac{c}{2}\rfloor};1\bigr)$ with respect to the valuation on $\breve{\mathbb Q}_p$ normalized by $\operatorname{val}(p)=1$.
Thus the dimension formula in \cite[Theorem~2.29]{HeSpecialADLV} gives
$$
 \operatorname{trdeg}_{\overline{\mathbb F}_p}k\leq\dim X_{\mu_G}(\mathbf F)
 \leq\frac{1}{2}\langle\rho,\mu\rangle=\frac{s(c-s)}{2}.
$$
If $h=0$ and $c=2c'+1\geq3$, then $s\leq c'$.
Hence $\dim\mathscr C_{c,1}^{0,\mathrm{ss}}\leq\frac{c'(c'+1)}{2}$.
If $(c,h)=(4,2)$, then the rank of $\mathbf F$ on $\mathbb D(\ker\lambda_C)\cong M/\varpi M$ is $s$.
The pairing on $\mathbb D(\ker\lambda_C)$ induced by $e_{\lambda_C}$ gives $\ker\mathbf F=(\im\mathbf V)^\perp$.
We therefore have $4-s=\dim_\Omega\ker\mathbf F=\dim_\Omega\ker\mathbf V=\dim_\Omega\operatorname{Lie}(\ker\lambda_C)=m$.
Hence $\dim\mathscr C_{4,p^2}^{(m)}\leq\lfloor\frac{s(4-s)}{2}\rfloor=s=4-m$. This proves (ii).
\end{proof}

\begin{theorem}\label{thm:main-supersingular}
Assume that $g\geq2$ and $p\geq5$. Then
$$
 \dim(\mathscr S_g\setminus V)=\left\lfloor\frac{(g-1)^2}{4}\right\rfloor,
 \qquad
 \operatorname{codim}_{\mathscr S_g}(\mathscr S_g\setminus V)=\left\lfloor\frac{g}{2}\right\rfloor.
$$
\end{theorem}

\begin{proof}
Since the product morphism $\mathscr S_1\times\mathscr S_{g-1}\to\mathscr S_g$ is finite, its image in $\mathscr S_g\setminus V$ has dimension $\lfloor\frac{(g-1)^2}{4}\rfloor$.
Thus it suffices to prove that $\dim(\mathscr S_g\setminus V)\leq\lfloor\frac{(g-1)^2}{4}\rfloor$.
By Lemma~\ref{lem:reduction} and the finiteness of $\pi$, this bound follows if we show that $\dim Y\leq\lfloor\frac{(g-1)^2}{4}\rfloor$ when $Y\subseteq\pi^{-1}(\mathscr S_g)$, $u_y\ne\pm1$, and either $u_y$ has prime order or $u_y^2=-1$.

If $\operatorname{ord}(u_y)=\ell$ for a prime $\ell\ne p$, or if $u_y^2=-1$, then $\dim Y=\dim Y^{\mathrm{ss}}\leq d_{g-1}$ by Proposition~\ref{prop:tame}.
We may therefore assume that $\operatorname{ord}(u_y)=p$. Take $B_y,C_y,H_y,b,c,h$ as in Lemma~\ref{lem:fixed-c-gluing}.
Then $b+c=g$ and $c>0$. Since $B_y\times C_y$ is isogenous to $A_y$, both factors are supersingular.
By Lemma~\ref{lem:prime-order-decomposition} (iii), $\Phi_p(u_y|_{C_y})=0$ and $H_y\subseteq C_y[u_y-1]$.
By Lemma~\ref{lem:cyclotomic-degree}, we have $c=\frac{(p-1)r}{2}$ and $\operatorname{rank}C_y[u_y-1]=p^r$ for some $r\geq1$.
Thus $2h\leq r$.
By Lemma~\ref{lem:wild-c} (i), we have $\dim\mathscr C_{c,p^h}^{0,\mathrm{ss}}\leq \frac{p-1}{2}d_r$.
Below, we use $d_{i+j}\geq d_i+d_j$ for $i,j\geq0$.

If $h=0$, the polarization kernels are trivial, so $\dim Y\leq d_b+\frac{p-1}{2}d_r$ by Lemma~\ref{lem:small-pol-ss} and the third bound in Lemma~\ref{lem:fixed-c-gluing} with
$\mathscr B'=\mathscr B_{b,p^0}^{\mathrm{ss}}$ and $\mathscr C'=\mathscr C_{c,p^0}^{0,\mathrm{ss}}$.
Since $d_{2r-1}=r(r-1)\geq2d_r$, we have $d_{c-1}\geq\frac{p-5}{2}d_r+d_{2r-1}\geq \frac{p-1}{2}d_r$.
Thus
$$
 \dim Y\leq d_b+\frac{p-1}{2}d_r\leq d_b+d_{c-1}\leq d_{g-1}.
$$

It remains to treat $h>0$, so $b\geq1$.
Since $\operatorname{rank}H_y=p^{2h}$, we have $m\coloneqq\dim_\Omega\operatorname{Lie}H_y\leq2h$ (cf.\ \cite[Proposition~11.28]{MilneAlgebraicGroups}).
We apply the first and third inequalities in Lemma~\ref{lem:fixed-c-gluing} with $\mathscr B'=\mathscr B_{b,p^h}^{(m)}$ and $\mathscr C'=\mathscr C_{c,p^h}^{(m)}$,
and combine them with the bounds in Lemma~\ref{lem:anti-isometry-dimension}, Lemma~\ref{lem:fixed-factor} and Lemma~\ref{lem:wild-c} (i), using $h(b-h)\leq h(b-1)$, to obtain
$$
 \dim Y\leq \frac{p-1}{2}d_r+\min\{\frac{b(b+1)}{2},\,d_b+h(b-1)+h(2h+1)\}.
$$
Since $g-1=\frac{(p-5)r}{2}+(b+2r-1)$ and $r\geq2h$, we have
$$
 d_{g-1}-\frac{p-1}{2}d_r\geq d_{b+2r-1}-2d_r =d_{b-1}+(b-1)r+\left\lceil\frac{r^2}{2}\right\rceil \geq d_{b-1}+2h(b-1)+2h^2.
$$
Thus it remains to show that $\min\{\frac{b(b+1)}{2},\,d_b+h(b-1)+h(2h+1)\}\leq d_{b-1}+2h(b-1)+2h^2$.
If $b=1,2$, then $\frac{b(b+1)}{2}\leq2b\leq d_{b-1}+2h(b-1)+2h^2$.
If $b\geq3$, we have
$$
 \bigl(d_{b-1}+2h(b-1)+2h^2\bigr)-\bigl(d_b+h(b-1)+h(2h+1)\bigr)
 =h(b-2)-\left\lfloor\frac{b}{2}\right\rfloor\geq0.
$$
Therefore $\dim Y\leq d_{g-1}$, as desired.
\end{proof}

\section{Proof of Theorem~\ref{thm:small-characteristic}}
\label{sec:completion}

Assume that $g\geq2$ and $N\geq3$. We retain the notation of \S\ref{sec:numerical-bounds}.

\subsection{Common dimension estimates}\label{sec:small-characteristic-upper-bounds}

We use the following lemma for both $p=3$ and $p=2$.
Recall that $d_n=\lfloor\frac{n^2}{4}\rfloor$.

\begin{lemma}\label{lem:small-characteristic-common-bound}
In the situation of Lemma~\ref{lem:fixed-c-gluing}, suppose that $\ell=p$, $\pi(Y)\subseteq\mathscr S_g$, and $\Phi_p(u_y)\ne0$.
Put $m=\dim_\Omega\operatorname{Lie}H_y$, $s=\min(b,c)$ and $t=\max(b,c)$.
Then $b,c>0$.
\begin{enumerate}[(i)]
\item We have $h\leq m\leq\min(2h,s)$.
Assume that $\mathscr B'\subseteq\mathscr B_{b,p^h}^{(m)}$ and $\mathscr C'\subseteq\mathscr C_{c,p^h}^{(m)}$.
Let $\delta_B$ and $\delta_C$ be upper bounds for
$\dim\mathscr B'$ and $\dim\mathscr C'$, respectively. Then
\begin{equation*}
 \dim Y\leq\min\left\{\frac{b(b+1)}{2}+\delta_C,\,
 \delta_B+\frac{c(c+1)}{2},\,\delta_B+\delta_C+\frac{m(m+1)}{2}\right\}.
\end{equation*}
\item In each of the following cases, we have $\dim Y\leq d_{g-1}$: (1) $h=0$; (2) $s=2$, $t\geq9$; (3) $s\geq3$, $t\geq8$.
\end{enumerate}
\end{lemma}

\begin{proof}
Since $u_y\ne1$, we have $C_y=\im(u_y-1)\ne0$ and hence $c>0$.
The identity $(u_y-1)\Phi_p(u_y)=0$ implies that $B_y$ contains the nonzero image of $\Phi_p(u_y)$, so $b>0$.
Note that $b+c=g$ by Lemma~\ref{lem:prime-order-decomposition} (ii).

For (i), we apply Lemma~\ref{lem:small-pol-ss} to $(B_y,\lambda_{B_y})$ and $(C_y,\lambda_{C_y})$ to obtain
$h\leq m\leq\min(2h,b,c)=\min(2h,s)$.
Thus (i) follows from Lemma~\ref{lem:anti-isometry-dimension} and Lemma~\ref{lem:fixed-c-gluing}.
In case (ii)(1), we have
$(A_y,\lambda_y)\cong(B_y,\lambda_{B_y})\times(C_y,\lambda_{C_y})$ and $\dim Y\leq d_b+d_c\leq d_{g-1}$.

For (ii)(2) and (ii)(3), we may take $\delta_B=d^m_{b,h}$ and $\delta_C=d^m_{c,h}$ in (i) by Lemma~\ref{lem:small-pol-ss}.
Thus $\dim Y\leq\frac{s(s+1)}{2}+d^m_{t,h}$.
In case (ii)(2), we have $h\leq2$, so $d^m_{t,h}\leq d_t+2$.
Thus $\dim Y\leq3+d_t+2\leq d_{t+1}=d_{g-1}$, since $d_{t+1}-d_t=\lceil\frac{t}{2}\rceil\geq5$.

We now consider case (ii)(3).
By definition, we have $d^m_{t,h}\leq d_t+\lfloor\frac{h(t-h)}{4}\rfloor$.
Thus it suffices to show
$$
 \frac{s(s+1)}{2}+d_t+\left\lfloor\frac{h(t-h)}{4}\right\rfloor\leq d_{s+t-1}=d_{g-1}.
$$
For $s=3$, we have $h(t-h)\leq3(t-3)$ and
$6+\lfloor\frac{3(t-3)}{4}\rfloor\leq t+1$.
Thus $6+d_t+\lfloor\frac{h(t-h)}{4}\rfloor\leq d_t+t+1=d_{t+2}=d_{g-1}$.
For $s\geq4$, we have $h(t-h)=h(t-8)+16-(h-4)^2\leq s(t-8)+16$.
Combining this bound with $4d_{s+t-1}\geq(s+t-1)^2-1$ and $4d_t\leq t^2$, we obtain
$$
 4\left(d_{s+t-1}-d_t-\frac{s(s+1)}{2}\right)-h(t-h)
 \geq(s-4)(t-s)+2(t-8)\geq0 .
$$
This finishes the proof.
\end{proof}

\subsection{The case $p=3$}

In this subsection, we assume that $p=3$.

Since $r=2c/(p-1)=c$, Lemma~\ref{lem:wild-c} (i) gives only
$\dim\mathscr C_{c,p^h}^{0,\mathrm{ss}}\leq d_c$.
For $g\geq5$, this bound is insufficient to obtain
$\dim Y\leq d_{g-1}$ when $b=0$ or $b=h=1$, since
Lemma~\ref{lem:fixed-c-gluing} gives only $\dim Y\leq d_c$
and $\dim Y\leq 1+d_c$, respectively.
For $b=0$, Lemma~\ref{lem:three-lattices} gives a sharper bound
using Lemma~\ref{lem:wild-c} (ii).
For $b=h=1$ and $c=4$, Lemma~\ref{lem:three-lattices} proves
$\dim\mathscr C_{4,p}^{0,\mathrm{ss}}\leq3$ by passing to a
polarization of degree $p^4$.
For $b=h=1$ and $c\geq5$, the proof of
Theorem~\ref{thm:main-characteristic-three} applies
Lemma~\ref{lem:principally-polarized-quotient} and counts
subgroups $L\cong\alpha_p$ in a principally polarized quotient
$D$ according to its $a$-number.
In the exceptional case $g=4$, Lemma~\ref{lem:small-genus-three}
establishes $\dim(\mathscr S_4\setminus V)=3$ by constructing
a family of quotients parametrized by $\LGr(2,4)$.

\begin{lemma}\label{lem:small-genus-three}
We have $\dim(\mathscr S_2\setminus V)=0$, $\dim(\mathscr S_3\setminus V)=1$, and $\dim(\mathscr S_4\setminus V)=3$.
\end{lemma}

\begin{proof}
By \cite[Theorem~1.1]{ViehmannOort}, $\dim(\mathscr S_g\setminus V)\leq d_g-1$.
For $g=2,3$, the image of the finite product morphism
$\mathscr S_1\times\mathscr S_{g-1}\to\mathscr S_g$ lies in
$\mathscr S_g\setminus V$ and has dimension $d_{g-1} =d_{g}-1$, so equality follows.
For $g=4$, it remains to show that $\dim(\mathscr S_4\setminus V)\geq3$.
By \cite[Theorem~1.2 (1)]{LinXueYu26}, there exists a polarized superspecial abelian fourfold
$(A_0,\lambda_0)$ over $\mathbb F_3$ with Frobenius $F_{A_0}$ such that
$F_{A_0}^2=-3$, $\ker\lambda_0=\ker F_{A_0}$, and $f:=\frac{F_{A_0}-1}{2}\in\End(A_0)$.
Since $A_0$ is superspecial and $\ker\lambda_0=\ker F_{A_0}$, we have $\ker\lambda_0\cong\alpha_3^4$ over $\overline{\mathbb F}_3$.
Fix a level structure on $A_0$.
Since each quotient isogeny $A_0 \to A_0/K$ has degree prime to $N$,
it induces a level structure on $A_0/K$.
Thus we obtain a morphism $\LGr(2,4) \to \mathscr S_4$
by sending each Lagrangian subgroup $K \subseteq \ker\lambda_0$
to $A_0/K$.
This morphism is finite by \cite[Proposition~6.4 and Corollary~6.7]{KY24},
since its composition with the forgetful morphism to the coarse
moduli space without level structure is finite.
Here $\LGr(2,4)$ is the Lagrangian Grassmannian.

We show that the image of this morphism is contained in $\mathscr S_4\setminus V$.
By $F_{A_0}^2=-3$, the endomorphism $f$ has order three.
Since $\lambda_0$ is defined over $\mathbb F_3$, we have
\[
F_{A_0}^\vee\lambda_0 F_{A_0}
=V_{A_0^\vee}F_{A_0^\vee}\lambda_0
=3\lambda_0
=-\lambda_0 F_{A_0}^2.
\]
Therefore, we have
$F_{A_0}^\vee\lambda_0=-\lambda_0 F_{A_0}$. Hence
\[
4f^\vee\lambda_0 f
=(F_{A_0}^\vee-1)\lambda_0(F_{A_0}-1)
=\lambda_0(1-F_{A_0}^2)
=4\lambda_0,
\]
so $f$ preserves $\lambda_0$.
Since $f-1=-f^2F_{A_0}$ and $\ker\lambda_0=\ker F_{A_0}$, we have $f|_{\ker\lambda_0}=1$.
Since $(f-1)(A_0)=A_0\not\subseteq K$, the induced polarized
automorphism of $A_0/K$ is nontrivial and hence has order three.
Thus the image of $\operatorname{LGr}(2,4)\to\mathscr S_4$
lies in $\mathscr S_4\setminus V$.
Hence, by finiteness of the morphism, we have $\dim(\mathscr S_4\setminus V)\geq\dim\LGr(2,4)=3$, which completes the proof.
\end{proof}

\begin{lemma}\label{lem:three-lattices}
Assume that $c\geq1$ and put $c'=\lfloor\frac{c}{2}\rfloor$. Then
$$
 \dim\mathscr C_{c,1}^{0,\mathrm{ss}}\leq \frac{c'(c'+1)}{2},\qquad
 \dim\mathscr C_{4,p}^{0,\mathrm{ss}}\leq3 .
$$
\end{lemma}

\begin{proof}
For odd $c\geq3$, the first bound follows from Lemma~\ref{lem:wild-c} (ii).
For $c=1$, we have $\dim\mathscr C_{1,1}^{0,\mathrm{ss}}=0$.
For even $c=2c'$, fix a principally polarized supersingular elliptic curve $(E,\lambda_E)$ with an automorphism $u_E$ of order $p$.
One may take \(E:y^2=x^3-x\) with \(u_E(x,y)=(x+1,y)\).
We have a morphism
$$
 \mathscr C_{2c',1}^{0,\mathrm{ss}}\longrightarrow\mathscr C_{2c'+1,1}^{0,\mathrm{ss}},
 \qquad (C,\lambda_C,u)\longmapsto(C\times E,\lambda_C\times\lambda_E,u\times u_E).
$$
Since this morphism is finite, we have
$\dim\mathscr C_{2c',1}^{0,\mathrm{ss}}\leq\dim\mathscr C_{2c'+1,1}^{0,\mathrm{ss}}\leq\frac{c'(c'+1)}{2}$.

For the second bound, let $\Omega\supseteq\overline{\mathbb F}_p$ be an algebraically closed field and fix
$(C,\lambda_C,u)\in\mathscr C_{4,p}^{0,\mathrm{ss}}(\Omega)$.
Since $u-1$ kills $\ker\lambda_C$, we have $u-1=\eta\lambda_C$ for an isogeny $\eta\colon C^\vee\to C$.
Since $\deg(u-1)=p^4$ by Lemma~\ref{lem:cyclotomic-degree}, we have $\deg\eta=p^2$.
Let $e_\eta\colon\ker\eta\times\ker(\eta^\vee)\to\mathbb G_m$ be the perfect pairing attached to the isogeny $\eta$.
By dualizing $u-1=\eta\lambda_C$ and using $u^\vee\lambda_Cu=\lambda_C$, we obtain $\eta^\vee=-u^{-1}\eta$.
Since $-u^{-1}$ is an automorphism of $C$, we have $\ker(\eta^\vee)=\ker\eta$.

There exists a subgroup scheme $K\subset\ker\eta$ isomorphic to $\alpha_p$ with $K=K^\perp$, where $K^\perp$ is the annihilator of $K$ under $e_\eta$.
To see this, note that the local-local group scheme $\ker\eta$ contains a subgroup scheme isomorphic to $\alpha_p$.
If $\ker\eta\not\cong\alpha_p^2$, its subgroup $K$ of rank $p$ is unique, since two distinct subgroups of rank $p$ would generate $\alpha_p^2$.
Since $e_\eta$ is perfect, $K^\perp$ has rank $p$, hence $K^\perp=K$.
If $\ker\eta\cong\alpha_p^2$, the form induced by $e_\eta$ on the two-dimensional $\Omega$-vector space $\mathbb D(\ker\eta)$ has an isotropic line.
The corresponding subgroup scheme $K$ has rank $p$ and satisfies $K\subseteq K^\perp$.
Hence $K=K^\perp$.

To apply Lemma~\ref{lem:wild-c} (ii), we will construct a triple
$(C',\lambda_{C'},u')\in\mathscr C_{4,p^2}^{0,\mathrm{ss}}(\Omega)$ and an isogeny $q\colon C'\to C$ such that
$\ker q\cong\alpha_p$, $\lambda_{C'}=q^\vee\lambda_Cq$, and $qu'=uq$.
Set $C'=(C^\vee/K)^\vee$ and let $q\colon C'\to C$ be the dual of the quotient morphism
$q^\vee\colon C^\vee\to(C')^\vee$. Write $\eta=\bar\eta q^\vee$ with $\bar\eta\colon(C')^\vee\to C$.
We have an exact sequence
$$
 0\to K\to\ker\eta\xrightarrow{q^\vee}\ker\bar\eta\to0.
$$
By Cartier duality, we obtain an exact sequence
$$
 0\to\ker(\bar\eta^\vee)\to\ker(\eta^\vee)\xrightarrow{\bar\eta^\vee}\ker q\to0.
$$
The identifications $\ker(\eta^\vee)\cong(\ker\eta)^D$ and $\ker q\cong K^D$ give $\ker(\bar\eta^\vee)=K^\perp=K$.
Thus $\bar\eta^\vee=(\eta')^\vee q^\vee$ for an isomorphism $\eta'\colon(C')^\vee\to C'$.
Hence $\eta=q\eta'q^\vee$.

Put $\lambda_{C'}=q^\vee\lambda_Cq$ and $u'=1+\eta'\lambda_{C'}$.
The equality $q(u'-1)=\eta\lambda_Cq=(u-1)q$ gives $qu'=uq$.
It follows that $u'^\vee\lambda_{C'}u'=\lambda_{C'}$ and $q\Phi_p(u')=\Phi_p(u)q=0$.
Since $\ker q$ is finite, we have $\Phi_p(u')=0$ and hence $(u')^p=1$.
We have $\ker q\cong K^D\cong\alpha_p$, $\deg\lambda_{C'}=p^4$, and $\ker\lambda_{C'}=C'[u'-1]$.
Since $\Phi_p(1)=p$, the equality $\Phi_p(u')=0$ implies $C'[u'-1]\subseteq C'[p]$.
Thus $(C',\lambda_{C'},u')\in\mathscr C_{4,p^2}^{0,\mathrm{ss}}(\Omega)$.
This completes the construction of the triple $(C',\lambda_{C'},u')$ and the isogeny $q$.

Put $m=\dim_\Omega\operatorname{Lie}(\ker\lambda_{C'})$ and let $k$ be the algebraic closure in $\Omega$
of the residue field of the point $(C',\lambda_{C'},u')$ of $\mathscr C_{4,p^2}^{(m)}$.
Then $(C',\lambda_{C'},u')$ is defined over $k$, and by Lemma~\ref{lem:wild-c} (ii) we have
$\operatorname{trdeg}_{\overline{\mathbb F}_p}k\leq4-m$.
Since relative Frobenius kills $\ker q\cong\alpha_p$, the subgroup $\ker q$ is determined by the one-dimensional subspace
$\operatorname{Lie}(\ker q)\subseteq\operatorname{Lie}(\ker\lambda_{C'})$ (cf.\ \cite[Exp.~VII$_{\mathrm A}$, 7.5]{SGA3I}).
The subspace $\operatorname{Lie}(\ker q)$ defines a point of $\mathbb P_k(\operatorname{Lie}(\ker\lambda_{C'}))$.
Let $k'$ be the algebraic closure in $\Omega$ of the residue field of this point.
Then $\ker q$ is defined over $k'$ and $\operatorname{trdeg}_k k'\leq m-1$.

The quotient $C'/\ker q$ is a model of $C$ over $k'$.
By Chow's rigidity theorem, $\lambda_C$ and $u$ are also defined over $k'$.
We obtain $\operatorname{trdeg}_{\overline{\mathbb F}_p}k'\leq(4-m)+(m-1)=3$.
Since $(C,\lambda_C,u)$ was arbitrary,
this proves the second bound.
\end{proof}

Recall that for an abelian variety $A$ over a field $k$ of characteristic $p$, its $a$-number is
$a(A)=\dim_k\Hom_k(\alpha_p,A)=\dim_k\Hom_k(\alpha_p,A[p])$.
If $a(A)>0$, the subgroups $K\subset A$ isomorphic to $\alpha_p$ are parametrized by the
$(a(A)-1)$-dimensional projective space $\mathbb P(\Hom_k(\alpha_p,A))$.
See \cite[Appendix~A, \S6]{GorenHilbertModularForms}.

\begin{theorem}\label{thm:main-characteristic-three}
Assume that $g\geq2$. Then
$$
 \dim(\mathscr S_g\setminus V)=
 {\let\quad\enspace\begin{cases}
  3 & \text{if } g=4,\\
  \left\lfloor\frac{(g-1)^2}{4}\right\rfloor & \text{otherwise}
 \end{cases}},
 \;
 \operatorname{codim}_{\mathscr S_g}(\mathscr S_g\setminus V)=
 \begin{cases}
  1 & \text{if } g=4,\\
  \left\lfloor\frac g2\right\rfloor & \text{otherwise}.
 \end{cases}
$$
\end{theorem}

\begin{proof}
By Lemma~\ref{lem:small-genus-three}, we may assume $g\geq5$.
Since the product morphism $\mathscr S_1\times\mathscr S_{g-1}\to\mathscr S_g$ is finite, its image in $\mathscr S_g\setminus V$ has dimension $d_{g-1}$.
Thus it suffices to prove that $\dim(\mathscr S_g\setminus V)\leq d_{g-1}$.
By Lemma~\ref{lem:reduction} and the finiteness of $\pi$, this bound follows if we show that $\dim Y\leq d_{g-1}$
when $\pi(Y)\subseteq\mathscr S_g$, $u_y\ne\pm1$, and either $u_y$ has prime order or $u_y^2=-1$.
If $\operatorname{ord}(u_y)=\ell$ for a prime $\ell\ne p$, or if $u_y^2=-1$, then $\dim Y\leq d_{g-1}$ by Proposition~\ref{prop:tame}.
If $\Phi_p(u_y)=0$, then by Lemma~\ref{lem:three-lattices} we have
$\dim Y\leq\frac{g'(g'+1)}{2}\leq d_{g-1}$, where $g'=\lfloor\frac{g}{2}\rfloor$.
Thus we may assume that $\operatorname{ord}(u_y)=p$ and $\Phi_p(u_y)\ne0$.
We use the notation of Lemma~\ref{lem:small-characteristic-common-bound}.
By Lemma~\ref{lem:small-characteristic-common-bound} (ii)(1), we may assume that $h>0$. By Lemma~\ref{lem:cyclotomic-degree}, we have
$\operatorname{rank}\ker(u_y|_{C_y}-1)=p^c$.
The inclusion $H_y\subseteq\ker(u_y|_{C_y}-1)$ then gives $2h\leq c$.

Suppose first that $s=1$.
Since $c\geq2h\geq2$, we have $b=h=1$ and $c=g-1\geq4$.
If $c=4$, then by Lemma~\ref{lem:fixed-c-gluing} and Lemma~\ref{lem:three-lattices} we have
$\dim Y\leq1+\dim\mathscr C_{4,p}^{0,\mathrm{ss}}\leq1+3=d_4$.
Suppose further that $c\geq5$.
By Lemma~\ref{lem:principally-polarized-quotient} (i) and (ii) there exist a subgroup scheme $K\subseteq\ker\lambda_{C_y}$,
an induced principal polarization $\lambda_D$ on $D\coloneqq C_y/K$, and a subgroup $L\subseteq D[p]$ with $L\cong\alpha_p$.
Since $u_y|_{H_y}=1$ and $K\subseteq H_y$, $u_y|_{C_y}$ descends to a polarized automorphism $u_D$ of $D$.
Then $\Phi_p(u_D)=0$.

Put $a\coloneqq a(D)$.
As in the proof of Lemma~\ref{lem:small-pol-ss}, choose a level $N$ structure on $(D,\lambda_D)$ and let $k$
be the algebraic closure in $\Omega$ of the residue field of the resulting point of $\mathscr S_c$.
The pair $(D,\lambda_D)$ is defined over $k$.
Let $k'$ be the algebraic closure in $\Omega$ of the residue field of the point of $\mathbb P(\Hom_k(\alpha_p,D[p]))$ corresponding to $\alpha_p\cong L\subseteq D[p]$.
Then $L$ is defined over $k'$ and $\operatorname{trdeg}_k k'\leq a-1$.
By Lemma~\ref{lem:principally-polarized-quotient} (iii), $(C_y,\lambda_{C_y})$ is defined over $k'$.
The forgetful morphism $\mathscr C_{c,p}^{(m)}\to\mathscr B_{c,p}^{(m)}$ is finite.
By Lemma~\ref{lem:small-characteristic-common-bound} (i), we have
$\dim Y\leq1+\operatorname{trdeg}_{\overline{\mathbb F}_p}k'\leq\operatorname{trdeg}_{\overline{\mathbb F}_p}k+a$.
If $a\leq3$, then by Lemma~\ref{lem:three-lattices} we have
$\dim Y\leq\frac{c'(c'+1)}{2}+3\leq d_c$, where $c'\coloneqq\lfloor\frac{c}{2}\rfloor$.
If $a\geq4$, the stratum of $\mathscr S_c$ with $a$-number $a=a(D)$ has dimension at most $d_c-d_a$ by \cite[Theorem~3.15 (1)]{Harashita04}.
Hence $\dim Y\leq d_c-d_a+a\leq d_c$.

Now suppose $s\geq2$. By Lemma~\ref{lem:wild-c}, we have
$\dim\mathscr C_{c,p^h}^{0,\mathrm{ss}}\leq d_c$ and $\dim\mathscr C_{4,p^2}^{0,\mathrm{ss}}\leq2$.
Let $\mathscr B'$ and $\mathscr C'$ be the closures of the points $(B_y,\lambda_{B_y})$ and $(C_y,\lambda_{C_y},u_y|_{C_y})$
in $\mathscr B_{b,p^h}^{(m)}$ and $\mathscr C_{c,p^h}^{(m)}$, respectively.
In Lemma~\ref{lem:small-characteristic-common-bound} (i), we take $\delta_B=d^m_{b,h}$ by Lemma~\ref{lem:small-pol-ss}.
By Lemma~\ref{lem:small-pol-ss} and Lemma~\ref{lem:wild-c}, we take $\delta_C=\min\{d^m_{c,h},d_c\}$ if $(c,h)\ne(4,2)$
and $\delta_C=\min\{d^m_{4,2},2\}$ if $(c,h)=(4,2)$.
By Lemma~\ref{lem:small-characteristic-common-bound} (ii), it remains to consider $2\leq s\leq t\leq8$, with $s=2$ when $t=8$.
We have $b+c=g\geq5$ by Lemma~\ref{lem:prime-order-decomposition} (ii).
Since $h>0$, we have $1\leq h\leq m\leq\min(2h,s)$ by Lemma~\ref{lem:small-characteristic-common-bound} (i).
We also have $2h\leq c$.
There are $163$ tuples $(b,c,h,m)$ satisfying these conditions.
For each of these tuples, direct calculation gives
$$
 \min\left\{\frac{b(b+1)}{2}+\delta_C,\,
 \delta_B+\frac{c(c+1)}{2},\,\delta_B+\delta_C+\frac{m(m+1)}{2}\right\}\leq d_{b+c-1}.
$$
This finishes the proof.
\end{proof}

\subsection{The case $p=2$}

In this subsection, we assume that $p=2$.

When $p=2$, the condition $\Phi_p(u_y|_{C_y})=0$ simply means
that $u_y|_{C_y}=-1$.
Since $-1$ acts trivially on $C_y[p]$, we have
$\mathscr C_{c,p^h}^{0,\mathrm{ss}}\cong
\mathscr B_{c,p^h}^{\mathrm{ss}}$.
Thus the automorphism imposes no additional restriction on
$(C_y,\lambda_{C_y})$.
On the other hand, this allows us to exploit positive-dimensional
families of gluings to obtain the lower bound $d_{g-1}+1$
and the exceptional lower bound $8$ for $g=6$
in Lemmas~\ref{lem:gluing-lower-bound-two}
and~\ref{lem:small-genus-two}.
For the upper bound, the case $u_y^2=-1$ is no longer tame
and is treated in Lemma~\ref{lem:two-pure-unitary}
using a unitary affine Deligne--Lusztig variety.
When $\operatorname{ord}(u_y)=2$ and $g\geq7$,
the estimates in Lemma~\ref{lem:small-characteristic-common-bound}
suffice except for five tuples $(b,c,h,m)$ with $b\leq c$.
We refine these estimates using the Ekedahl--Oort stratification
for $(b,c)=(2,6)$ and $(6,6)$
in Lemma~\ref{lem:small-pol-ss-two}
and the Dieudonn\'e module of $H_y$ for $(b,c)=(4,4)$
in Lemma~\ref{lem:small-fourfold-pair}.
To obtain both lower and upper bounds, we need to determine
the dimension of the space of gluings more precisely than
in Lemma~\ref{lem:anti-isometry-dimension}.
For this purpose, we recall the following dimension formula
for the automorphism groups of polarized $\mathrm{BT}_1$'s.

We refer to \cite[(2.1)--(2.3), (5.6)--(5.8), (9.2)]{OortStratification}
for the definitions of polarized truncated Barsotti--Tate groups
of level one ($\mathrm{BT}_1$'s), canonical filtrations,
and elementary sequences.
We denote a polarized $\mathrm{BT}_1$ by $(H,e)$, where $e$
is the perfect pairing on $H$ corresponding to the alternating
pairing on $\mathbb D(H)$.
Let $(H,e)$ be a polarized $\mathrm{BT}_1$ over an algebraically
closed field $k$ of characteristic $p$, of height $2r$
and elementary sequence $\nu=(\nu(1),\ldots,\nu(r))$.
By  \cite[\S\S7.29--7.30]{OortFoliationsLeaves} and \cite[Theorem~1.2]{OortStratification}, the dimension of $\underline{\operatorname{Isom}}_k\bigl((H,e),(H,e)\bigr)$
equals the codimension in $\mathscr A_r$ of the Ekedahl--Oort stratum of type $\nu$, which is
\begin{equation}\tag{$\ast$}\label{eq:small-bt-isometries}
 \frac{r(r+1)}{2}-\sum_{i=1}^{r}\nu(i) .
\end{equation}
Write $I_{r,1}$ for the local-local polarized $\mathrm{BT}_1$ of height $2r$ and $a$-number $1$.

For $m\in\{1,2\}$ and $n\geq m$, consider the functor in sets on $(\mathrm{Sch}/\overline{\mathbb F}_p)$ sending $T$ to the set of triples $(D,\lambda_D,L)$ with $(D,\lambda_D)\in\mathscr S_n(T)$ and $L\subseteq\ker(D\to D^{(p)})$ a finite locally free subgroup scheme of rank $p^m$, where $D\to D^{(p)}$ is the relative Frobenius over $T$.
This functor is represented by a closed subscheme $\mathscr D$ of a relative Grassmannian over $\mathscr S_n$.
Recall that $d_m=\lfloor\frac{m^2}{4}\rfloor$.

\begin{lemma}\label{lem:gluing-lower-bound-two}
Let $\mathscr D'$ be a nonempty reduced locally closed subscheme of $\mathscr D$.
Write $(\mathcal D,\lambda_{\mathcal D},\mathcal L)$ for the family over $\mathscr D'$ classified by $\mathscr D'\hookrightarrow\mathscr D$.
Put $\mathcal C=(\mathcal D/\mathcal L)^\vee$ and $\lambda_{\mathcal C}=q^\vee\lambda_{\mathcal D}q$, where $q\colon \mathcal C\to\mathcal D$ is the dual of $\mathcal D\to\mathcal D/\mathcal L$ followed by $\lambda_{\mathcal D}^{-1}$.
If the fiber $(\ker\lambda_{\mathcal C})_x$ has $a$-number $1$ for every $x\in\mathscr D'(\overline{\mathbb F}_p)$, then $\dim(\mathscr S_{n+m}\setminus V)\geq\dim\mathscr D'+d_m+m$.
\end{lemma}

\begin{proof}
Put $\mathcal H=\ker\lambda_{\mathcal C}$ over $\mathscr D'$.
Let $x\in\mathscr D'(\overline{\mathbb F}_p)$. Write $(\mathcal D_x,\lambda_{\mathcal D_x},\mathcal L_x)$ and $(\mathcal C_x,\lambda_{\mathcal C_x})$ for the fibers of the two families at $x$, and let $q_x\colon \mathcal C_x\to \mathcal D_x$ be the pullback of $q$ along $x$.
By Lemma~\ref{lem:principally-polarized-quotient} (iii), $\mathcal H_x=\ker\lambda_{\mathcal C_x}\subseteq \mathcal C_x[p]$ has rank $p^{2m}$. The isogeny $q_x$ also shows that $\mathcal C_x$ is supersingular.
Thus the classifying morphism $\mathscr D'\to\mathscr A_{n,p^m,1}$ of $(\mathcal C,\lambda_{\mathcal C})$ factors through $\mathscr B_{n,p^m}^{\mathrm{ss}}$.

The pairing on $\mathbb D(\mathcal H_x)$ induced by $e_{\lambda_{\mathcal C_x}}$ gives $\ker\mathbf F=(\im\mathbf V)^\perp$.
We therefore have $\dim_{\overline{\mathbb F}_p}\ker\mathbf F=\dim_{\overline{\mathbb F}_p}\ker\mathbf V=\dim_{\overline{\mathbb F}_p}\operatorname{Lie}\mathcal H_x$.
Since $\im\mathbf V\subseteq\ker\mathbf F$, we have $\dim_{\overline{\mathbb F}_p}\operatorname{Lie}\mathcal H_x\geq m$. On the other hand,
the inequality $\dim_{\overline{\mathbb F}_p}(\ker\mathbf F+\ker\mathbf V)\leq\dim_{\overline{\mathbb F}_p}\mathbb D(\mathcal H_x)=2m$ gives
$2(\dim_{\overline{\mathbb F}_p}\operatorname{Lie}\mathcal H_x-m)\leq\dim_{\overline{\mathbb F}_p}(\ker\mathbf F\cap\ker\mathbf V)=a(\mathcal H_x)=1$.
Thus $\dim_{\overline{\mathbb F}_p}\operatorname{Lie}\mathcal H_x=m$, so $\im\mathbf V=\ker\mathbf F$ and $\im\mathbf F=\ker\mathbf V$.
Hence, by Lemma~\ref{lem:principally-polarized-quotient}, $\mathcal H_x$ is a local-local $\mathrm{BT}_1$ of $a$-number $1$ and has polarized type $I_{m,1}$ by \cite[Theorem~9.4]{OortStratification}.
By Lemma~\ref{lem:principally-polarized-quotient} (i), we can recover $\ker q_x$ uniquely from $(\mathcal C_x,\lambda_{\mathcal C_x})$.
We then recover $(\mathcal D_x,\lambda_{\mathcal D_x})$ and $\mathcal L_x=\ker(q_x^\vee\lambda_{\mathcal D_x})$ by Lemma~\ref{lem:principally-polarized-quotient} (ii).
There are only finitely many choices of level structure on $\mathcal D_x$. Thus $\mathscr D'\to\mathscr B_{n,p^m}^{\mathrm{ss}}$ is quasi-finite at every $x\in\mathscr D'(\overline{\mathbb F}_p)$.
Since the quasi-finite locus is open, the morphism is quasi-finite.
Hence its image has dimension $\dim\mathscr D'$.

Let $\mathscr S_m^{(1)}\subseteq\mathscr S_m$ be the stratum with $a$-number $1$. By \cite[Theorem~3.15 (1)]{Harashita04}, we have $\dim \mathscr S_m^{(1)}=d_m$.
Let $(\mathcal B,\lambda_{\mathcal B})$ be the pullback of $(\mathcal X,\lambda_{\mathcal X})$ along $\mathscr S_m^{(1)}\hookrightarrow\mathscr A_m$.
Put $W=\mathscr S_m^{(1)}\times_{\overline{\mathbb F}_p}\mathscr D'$.
We also write $(\mathcal B,\lambda_{\mathcal B})$ for its pullback along $W\to \mathscr S_m^{(1)}$
and write $(\mathcal C,\lambda_{\mathcal C})$ and $\mathcal H$ for their pullbacks along $W\to\mathscr D'$.
Set $\mathcal I\coloneqq\underline{\operatorname{Isom}}^{-}_W((\mathcal B[p],e_{p\lambda_{\mathcal B}}),(\mathcal H,e_{\lambda_{\mathcal C}}))$.
For $w\in W(\overline{\mathbb F}_p)$, write $(\mathcal B_w,\lambda_{\mathcal B_w})$ and $(\mathcal C_w,\lambda_{\mathcal C_w})$ for the two polarized fibers. Both $\mathcal B_w[p]=\ker(p\lambda_{\mathcal B_w})$ and $\ker\lambda_{\mathcal C_w}$ have polarized type $I_{m,1}$.
Since $p=2$, isometries are also anti-isometries. The elementary sequence of $I_{m,1}$ is $(0)$ for $m=1$ and $(0,1)$ for $m=2$.
For every $w\in W(\overline{\mathbb F}_p)$, the fiber $\mathcal I_w$ is nonempty, and $\dim\mathcal I_w=m$ by \eqref{eq:small-bt-isometries}.
Thus $\dim\mathcal I=\dim W+m=\dim\mathscr D'+d_m+m$.

Let $\varphi\colon(\mathcal B[p])_{\mathcal I}\xrightarrow{\sim}\mathcal H_{\mathcal I}$ be the universal anti-isometry and let $\Gamma_\varphi$ be its graph.
The graph $\Gamma_\varphi$ is maximal isotropic in $(\mathcal B[p]\times_W\mathcal H)_{\mathcal I}$, so the pullback of $p\lambda_{\mathcal B}\times\lambda_{\mathcal C}$ to $\mathcal I$ descends to a principal polarization $\lambda_{\mathcal A}$ on $\mathcal A=(\mathcal B\times_W\mathcal C)_{\mathcal I}/\Gamma_\varphi$ (cf.\ \cite[(30)]{KaniHurwitz}).
Since $\mathcal H$ is killed by $2$, the automorphism $(1,-1)$ of $(\mathcal B\times_W\mathcal C)_{\mathcal I}$
preserves $\Gamma_\varphi$ and descends to an automorphism of $\mathcal A$.
The pair $(\mathcal A,\lambda_{\mathcal A})$ defines a classifying map $\alpha\colon\mathcal I\to\mathscr A_{n+m,1,1}$.
We show that $\alpha$ is quasi-finite.
Fix a geometric point $(A,\lambda_A)$ of the target.
There are only finitely many choices for the automorphism
$u\in\operatorname{Aut}(A,\lambda_A)$ induced by $(1,-1)$.
Since $\Gamma_\phi$ intersects each factor trivially,
we may regard $B$ and $C$ as abelian subvarieties of $A$.
As multiplication by $2$ is surjective, we have
$
B=\operatorname{im}(1+u)$, and 
$C=\operatorname{im}(1-u).
$
In particular, $u\neq\pm1$.
The restrictions of $\lambda_A$ to $B$ and $C$ determine
$p\lambda_B$ and $\lambda_C$, respectively, and hence
$\lambda_B$ and $\lambda_C$.
Moreover, we recover $\Gamma_\phi$, and thus $\phi$,
as the kernel of the addition map $B\times C\to A$.
The quasi-finiteness of
$\mathscr D'\to\mathscr B_{n,p^m}^{\mathrm{ss}}$
and the finiteness of the choices of level structures
and polarized isomorphisms now imply that $\alpha$
is quasi-finite.
Let $\rho\colon\mathscr A_{n+m}\to\mathscr A_{n+m,1,1}$ be the finite \'etale covering forgetting the level structure.
The fibers of $\mathcal A\to\mathcal I$ are supersingular.
Hence $\overline{\rho^{-1}(\alpha(\mathcal I))}\subseteq\mathscr S_{n+m}\setminus V$.
Therefore $\dim\overline{\rho^{-1}(\alpha(\mathcal I))}=\dim\overline{\alpha(\mathcal I)}=\dim\mathcal I=\dim\mathscr D'+d_m+m$, as required.
\end{proof}

\begin{lemma}\label{lem:small-genus-two}
We have $\dim(\mathscr S_g\setminus V)\geq d_{g-1}+1$ for $g\geq2$.
For $g=2,3,4,5,6$, we have $\dim(\mathscr S_g\setminus V)=1,2,4,5,8$, respectively.
\end{lemma}

\begin{proof}
The dimensions for $g=2,3,4$ follow from \cite{Ibukiyama20}, \cite{KYY21}, and \cite[Theorem~7.1]{KY24}, respectively.
Assume that $g\geq5$.
For each $(m,n)$, let $(\mathcal D,\lambda_{\mathcal D},\mathcal L)$ be the universal triple over $\mathscr D$.
Put $\mathcal C=(\mathcal D/\mathcal L)^\vee$ and let $q\colon\mathcal C\to\mathcal D$ be given by $q=\lambda_{\mathcal D}^{-1}\circ(\mathcal D\to\mathcal D/\mathcal L)^\vee$.
Put $\lambda_{\mathcal C}=q^\vee\lambda_{\mathcal D}q$.
Let $\mathscr D'\subseteq\mathscr D$ be the reduced locally closed subscheme whose $\overline{\mathbb F}_p$-points $x$ satisfy $a(\ker\lambda_{\mathcal C_x})=1$ and the following conditions.
For $(m,n)=(1,g-1)$, we require $a(\mathcal D_x)=2$ and $\mathcal L_x\cong\alpha_p$.
For $(m,n)=(2,4)$, we require that $(\mathcal D_x,\lambda_{\mathcal D_x})$ has elementary sequence $(0,0,1,2)$ and $a(\mathcal L_x)=1$.
By Lemma~\ref{lem:gluing-lower-bound-two} and \cite{ViehmannOort}, it suffices to show that $\dim\mathscr D'=d_n$ for $(m,n)=(1,g-1)$ and $\dim\mathscr D'=5$ for $(m,n)=(2,4)$.

To show that $\mathscr D'$ is nonempty, take principally polarized supersingular abelian varieties $(D_1,\lambda_{D_1})$ and $(D_2,\lambda_{D_2})$ of dimensions $m$ and $n-m$, respectively, with $a(D_1)=a(D_2)=1$.
Let $L$ be the kernel of the relative Frobenius $D_1\to D_1^{(p)}$.
Choose a level $N$ structure on $D_1\times D_2$ and put $x\coloneqq(D_1\times D_2,\lambda_{D_1}\times\lambda_{D_2},L\times\{0\})\in\mathscr D(\overline{\mathbb F}_p)$.
We verify that $a(\ker\lambda_{\mathcal C_x})=1$.
Since $D_1/L\cong D_1^{(p)}$, we have $\mathcal C_x=\bigl((D_1\times D_2)/(L\times\{0\})\bigr)^\vee\cong(D_1^{(p)})^\vee\times D_2^\vee$.
The relative Frobenius on $D_1$ pulls back $\lambda_{D_1}^{(p)}$ to $p\lambda_{D_1}$. The definition of $\lambda_{\mathcal C}$ therefore gives $\lambda_{\mathcal C_x}=p(\lambda_{D_1}^{(p)})^{-1}\times\lambda_{D_2}^{-1}$.
Thus $\ker\lambda_{\mathcal C_x}\cong D_1^{(p)}[p]$ and $a(\ker\lambda_{\mathcal C_x})=a(D_1)=1$.
Note that the condition $a(\ker\lambda_{\mathcal C_x})=1$ is open in $\mathscr D$.

First take $(m,n)=(1,g-1)$.
Then $a(D_1\times D_2)=2$ and $L\cong\alpha_p$. Hence $\mathscr D'$ is nonempty.
The stratum $\mathscr S_n^{(2)}\subseteq\mathscr S_n$ with $a$-number $2$ has pure dimension $d_n-1$ by \cite[Theorem~3.15 (1)]{Harashita04}.
The projection $\mathscr D\times_{\mathscr S_n}\mathscr S_n^{(2)}\to\mathscr S_n^{(2)}$ is a projective morphism whose reduced geometric fibers are isomorphic to $\mathbb P^1$ (cf.\ \cite[Exp.~VII$_{\mathrm A}$, 7.5]{SGA3I}).
Hence $\mathscr D\times_{\mathscr S_n}\mathscr S_n^{(2)}$ has pure dimension $(d_n-1)+1=d_n$.
Since $\mathscr D'$ is nonempty and open in $\mathscr D\times_{\mathscr S_n}\mathscr S_n^{(2)}$, we have $\dim\mathscr D'=d_n$.

Now assume that $g=6$ and take $(m,n)=(2,4)$.
Let $\mathscr S_4^{(\nu)}\subseteq\mathscr S_4$ be the Ekedahl--Oort stratum of elementary sequence $\nu=(0,0,1,2)$.
The entire Ekedahl–Oort stratum of type \(\nu=(0,0,1,2)\) is contained in \(\mathscr S_4\) by \cite[§6.1]{KY24}, since \(\nu(2)=0\). It has pure dimension \(\sum_i\nu(i)=3\) by \cite[Theorem~1.2]{OortStratification}.
For $(D,\lambda_D)\in\mathscr S_4^{(\nu)}(\overline{\mathbb F}_p)$, we have $D[p]\cong I_{2,1}\times I_{2,1}$ by \cite[\S4.4]{PriesPTorsion}.
We have $x\in\mathscr D'(\overline{\mathbb F}_p)$ since $(D_1\times D_2)[p]\cong I_{2,1}\times I_{2,1}$ and $a(L)=a(D_1)=1$.
The projection $\mathscr D\times_{\mathscr S_4}\mathscr S_4^{(\nu)}\to\mathscr S_4^{(\nu)}$ is projective.
We show that its fibers over closed points are irreducible of dimension $2$.

Fix $(D,\lambda_D)\in\mathscr S_4^{(\nu)}(\overline{\mathbb F}_p)$.
By \cite[Exp.~VII$_{\mathrm A}$, 7.5]{SGA3I}, the fiber over $(D,\lambda_D)$ is isomorphic to the closed subscheme $Z$ of $\operatorname{Gr}_{\overline{\mathbb F}_p}(2,\operatorname{Lie}D)$ parametrizing subspaces stable under the $p$-operation $v\mapsto v^{[p]}$.
The isomorphism $D[p]\cong(D_1\times D_2)[p]$ induces an identification $\operatorname{Lie}D\cong\operatorname{Lie}D_1\oplus\operatorname{Lie}D_2$ under which $(v_1,v_2)^{[p]}=(v_1^{[p]},v_2^{[p]})$.
The $p$-operation on each two-dimensional space $\operatorname{Lie}D_i$ is nilpotent with kernel of dimension $a(D_i)=1$.
The $p$-operation vanishes on its one-dimensional image, since otherwise it would map that image onto itself and would not be nilpotent.
Thus $(v^{[p]})^{[p]}=0$ for all $v\in\operatorname{Lie}D$, and the kernel has dimension $1+1=2$.
Let $z_0\in Z(\overline{\mathbb F}_p)$ be the point corresponding to the kernel of the $p$-operation.
There is a surjective morphism from the quasi-affine scheme $\{v\in\operatorname{Lie}D\cong\mathbb A^4\mid v^{[p]}\ne0\}$ to $Z\setminus\{z_0\}$, given by $v\mapsto\operatorname{span}\{v,v^{[p]}\}$.
For each two-dimensional subspace $E$ in the target, the fiber over $E$ is the nonempty open subscheme $\{v\in E\mid v^{[p]}\ne0\}$, and hence has dimension $2$.
Hence $Z\setminus\{z_0\}$ is irreducible of dimension $4-2=2$.

Fix $v\in\operatorname{Lie}D$ with $v^{[p]}\ne0$, and choose $w$ so that $v^{[p]}$ and $w$ form a basis of the kernel of the $p$-operation.
There is a morphism $\mathbb A^1\to Z$ given by $t\mapsto\operatorname{span}\{v^{[p]},w+tv\}$.
For $t\ne0$, the image lies in $Z\setminus\{z_0\}$, since $(w+tv)^{[p]}=t^pv^{[p]}\ne0$.
The image of $0$ is $z_0$.
Thus the closure of $Z\setminus\{z_0\}$ is $Z$.
Thus the fibers of the projection $\mathscr D\times_{\mathscr S_4}\mathscr S_4^{(\nu)}\to\mathscr S_4^{(\nu)}$ over closed points are irreducible of dimension $2$. Hence $\mathscr D\times_{\mathscr S_4}\mathscr S_4^{(\nu)}$ has pure dimension $3+2=5$.
Since $\mathscr D'$ is nonempty and open in $\mathscr D\times_{\mathscr S_4}\mathscr S_4^{(\nu)}$, we have $\dim\mathscr D'=5$.
This completes the proof.
\end{proof}

\begin{lemma}\label{lem:small-pol-ss-two}
For $2\leq m\leq4$, we have $\dim\mathscr B_{6,p^2}^{(m)}\leq10-\frac{(m-2)(m-1)}{2}$.
Moreover, $\dim\mathscr B_{6,p^4}^{\mathrm{ss}}\leq10$.
\end{lemma}

\begin{proof}
The involution $(B,\lambda_B)\mapsto(B^\vee,p\lambda_B^{-1})$ identifies $\mathscr B_{6,p^2}^{\mathrm{ss}}$ with $\mathscr B_{6,p^4}^{\mathrm{ss}}$, so the second bound follows from the first.
We use the notation of the proof of Lemma~\ref{lem:small-pol-ss} with $b=6$ and $h=2$.
It suffices to show that $\operatorname{trdeg}_{\overline{\mathbb F}_p}k'\leq10$.
We have $\operatorname{trdeg}_{\overline{\mathbb F}_p}k'\leq9+\sum_i r_i(a_i-r_i)-d_a\leq11$.
We may assume that $\sum_i r_i(a_i-r_i)-d_a=2$.
Hence both inequalities $\sum_i r_i(a_i-r_i)\leq2(a-1)$ and $2(a-1)-d_a\leq2$ are equalities.
The first equality forces $r_1=r_2=1$ and $a_1=a_2=a$.
The second equality combined with $2a=a_1+a_2\leq\sum_i a_i=6$ gives $a=3$.

Since $\sum_i a_i=6$, the equality $a_1=a_2=3$
implies that $\mathbf F_D$ on
$\operatorname{im}\mathbf F_D=\ker\mathbf V_D$
has three Jordan blocks of size two.
Thus $\mathbf F_D^3=0$ on $\mathbb D(D[p])$
and $\mathbf F_D^2$ has rank $3$.
By duality, the same holds for $\mathbf V_D$.
The canonical filtration contains $\im\mathbf V_D^2$ and $\im\mathbf V_D$ of dimensions $3$ and $6$.
Thus the elementary sequence $\nu$ of $D[p]$ satisfies $\nu(3)=0$ and $\nu(6)=3$, so $\nu=(0,0,0,1,2,3)$.
The Ekedahl--Oort stratum of type $\nu$ has dimension $6$ by \cite{OortStratification}, so $\operatorname{trdeg}_{\overline{\mathbb F}_p}k\leq6$.
Since $\operatorname{trdeg}_k k'\leq\sum_i r_i(a_i-r_i)=4$, we obtain $\operatorname{trdeg}_{\overline{\mathbb F}_p}k'\leq10$.
\end{proof}

\begin{lemma}\label{lem:two-pure-unitary}
Suppose that $\pi(Y)\subseteq\mathscr S_g$ and $u_y^2=-1$.
Then $\dim Y\leq\frac{g'(g'+1)}{2}$, where $g'=\lfloor\frac{g}{2}\rfloor$.
\end{lemma}

The proof is similar to that of Lemma~\ref{lem:wild-c}.

\begin{proof}
For even $g=2g'$, fix the supersingular elliptic curve $E$ given by $y^2+y=x^3$ with its principal polarization $\lambda_E$ and a level $N$ structure.
Choose $\omega\in\mathbb F_4$ with $\omega^2+\omega=1$.
Let $u_E\in\Aut(E,\lambda_E)$ be given by $(x,y)\mapsto(x+1,y+x+\omega)$. Then $u_E^2=-1$.
We have a quasi-finite morphism $Y\to\pi^{-1}(\mathscr S_{2g'+1})$ given by $(A,\lambda,u)\longmapsto(A\times E,\lambda\times\lambda_E,u\times u_E)$.
The closure of the image of $Y$ has dimension $\dim Y$, and $(u_y\times u_E)^2=-1$.
Thus it suffices to consider odd $g$.

We may assume that $g=2g'+1\geq3$.
Write $y\colon\operatorname{Spec}\Omega\to Y$ for the geometric generic point of $Y$.
Put $M=\mathbb D(A_y[p^\infty])$.
Put $\varpi=\sqrt{-1}-1$.
Since $u_y^2=-1$, we let $\varpi$ act on $M$ via $u_y-1$.
Write $\mathbf{W}(\Omega)[\varpi]=\mathbf{W}(\Omega)\otimes_{\mathbb Z_p}\mathbb Z_p[\varpi]$.
The ring $\mathbf{W}(\Omega)[\varpi]$ is a discrete valuation ring with uniformizer $\varpi$.
Since $M$ is free over $\mathbf{W}(\Omega)$, it is free of rank $g$ over $\mathbf{W}(\Omega)[\varpi]$.
Put $N=M[p^{-1}]$, $\breve{\mathbb Z}_p=\mathbf{W}(\overline{\mathbb F}_p)$ and $\breve{\mathbb Q}_p=\breve{\mathbb Z}_p[p^{-1}]$.
Take $N_0=\breve{\mathbb Q}_p^{2g}$,
with Frobenius given on the standard basis by $\mathbf F(e_{2j-1})=e_{2j}$ and $\mathbf F(e_{2j})=pe_{2j-1}$.
We may identify $N$ with
$N_0\otimes_{\breve{\mathbb Q}_p}\mathbf W(\Omega)[p^{-1}]$
as an isocrystal.
Note that in this basis, $\mathbf F^2=p\sigma^2$, where $\sigma$ is the Witt vector Frobenius.
The action of $\varpi$ on $N$ descends to $N_0$ since it commutes with $\mathbf F$.
Thus $N_0$ is a vector space over $\breve{\mathbb Q}_p\otimes_{\mathbb Q_p}\mathbb Q_p(\varpi)\cong\breve{\mathbb Q}_p(\varpi)$.
Choose a $\breve{\mathbb Q}_p(\varpi)$-linear isomorphism $N_0\cong\breve{\mathbb Q}_p(\varpi)^g$.

Via $N\cong\mathbf{W}(\Omega)[\varpi][p^{-1}]^g$, the lattice $M$ defines
an $\Omega$-point of the Witt vector affine Grassmannian for $\GL_{g,\mathbb Q_p(\varpi)}$.
Let $k$ be the algebraic closure in $\Omega$ of the residue field of the point represented by $M$. Then $A_y[p^\infty]$ is defined over $k$.
As in the proof of Lemma~\ref{lem:wild-c}, $(A_y,\lambda_y)$ is defined over $k$, and so is $(A_y,\lambda_y,u_y)$ by Chow's rigidity theorem.
Since the morphism forgetting the level structure is finite, the closure of $y$ has dimension at most $\operatorname{trdeg}_{\overline{\mathbb F}_p}k$.

Let $\langle\, ,\,\rangle\colon N\times N\to\mathbf{W}(\Omega)[p^{-1}]$ be the alternating form induced by $\lambda_y$.
Define the Hermitian form $\psi\colon N\times N\to\mathbf{W}(\Omega)[\varpi][p^{-1}]$ by $\psi(x,y)=\langle\sqrt{-1}x,y\rangle+\sqrt{-1}\langle x,y\rangle$.
The identity $\langle\mathbf Fx,\mathbf Fy\rangle=p\,\sigma(\langle x,y\rangle)$ shows that the matrix $(\langle e_j,e_\ell\rangle)_{1\leq j,\ell\leq 2g}$ is fixed by $\sigma^2$.
Thus the two forms restrict to $\langle\, ,\,\rangle\colon N_0\times N_0\to\breve{\mathbb Q}_p$ and $\psi\colon N_0\times N_0\to\breve{\mathbb Q}_p(\varpi)$.
Since the norm $\breve{\mathbb Q}_p(\varpi)^\times\to\breve{\mathbb Q}_p^\times$ is surjective, $\psi$ is split.
Choose a basis $f_1,\ldots,f_g$ of $N_0$ over $\breve{\mathbb Q}_p(\varpi)$ with $\psi(f_i,f_{g-j+1})=\delta_{ij}$ for $1\leq i,j\leq g$.
Set $\Lambda_0=\operatorname{span}_{\breve{\mathbb Z}_p[\varpi]}\{f_1,\ldots,f_g\}$ and
$\Lambda_{g'}=\operatorname{span}_{\breve{\mathbb Z}_p[\varpi]}
\{\varpi^{-1}f_1,\ldots,\varpi^{-1}f_{g'},f_{g'+1},\varpi^{-1}f_{g'+2},\ldots,\varpi^{-1}f_g\}$.

Let $G$ be the quasi-split unitary similitude group in $g$ variables for $\mathbb Q_p(\varpi)/\mathbb Q_p$.
Then $G_{\breve{\mathbb Q}_p}\cong\operatorname{GU}(N_0,\psi)$.
Since $\sqrt{-1}M=M$, the Hermitian dual $M^\#\coloneqq\{x\in N\mid\psi(x,M)\subseteq\mathbf{W}(\Omega)[\varpi]\}$ is also the dual of $M$ for $\langle\, ,\,\rangle$. Thus $M^\#=M$.
By \cite[Lemma~5.25]{FirstWilliams20} and the surjectivity of the norm $\mathbf W(\Omega)[\varpi]^\times\to\mathbf W(\Omega)^\times$,
there exists $\gamma\in G(\mathbf W(\Omega)[p^{-1}])$ such that
$M=\gamma(\Lambda_0\otimes_{\breve{\mathbb Z}_p}\mathbf W(\Omega))$.
Let $P$ be the stabilizer in $G(\breve{\mathbb Q}_p)$ of $\Lambda_{g'}$.
It follows from \cite[Proposition~2.19]{YangWildUnitary} that $P$ is a special maximal parahoric subgroup.
The identities $\Lambda_0=\varpi\Lambda_{g'}+\Lambda_{g'}^\#$ and $\Lambda_{g'}=\varpi^{-1}\{x\in\Lambda_0\mid\psi(x,x)\in p\breve{\mathbb Z}_p\}$ show that $\Lambda_0$ and $\Lambda_{g'}$ have the same stabilizer.

Let $\mathcal P$ be the parahoric model of $G$ over $\mathbb Z_p$ with $\mathcal P(\breve{\mathbb Z}_p)=P$.
We have the following injection on $\Omega$-points with the basis $f_1,\ldots,f_g$:
$$
\begin{gathered}
 G(\mathbf W(\Omega)[p^{-1}])/\mathcal P(\mathbf W(\Omega))
 \hookrightarrow
 \GL_g(\mathbf W(\Omega)[\varpi][p^{-1}])/\GL_g(\mathbf W(\Omega)[\varpi]),\\
 \gamma\mathcal P(\mathbf W(\Omega))\longmapsto\gamma\GL_g(\mathbf W(\Omega)[\varpi]).
\end{gathered}
$$
The $\Omega$-point corresponding to $M$ lies in the image of this map.
When we regard $M$ as a point of the Witt vector partial affine flag variety $LG/L^+\mathcal P$ via this map,
the algebraic closure of its residue field in $\Omega$ is again $k$.

The Cartan decompositions give the bijections
$$
\begin{gathered}
 \mathcal P(\mathbf W(\Omega))\backslash G(\mathbf W(\Omega)[p^{-1}])/\mathcal P(\mathbf W(\Omega))
 \xrightarrow{\sim}(\mathbb Z_{\geq0}^{g'})_+\oplus\mathbb Z,\\
 \GL_g(\mathbf W(\Omega)[\varpi])\backslash
 \GL_g(\mathbf W(\Omega)[\varpi][p^{-1}])/\GL_g(\mathbf W(\Omega)[\varpi])
 \xrightarrow{\sim}\mathbb Z^g_+.
\end{gathered}
$$
Here $(\mathbb Z_{\geq0}^{g'})_+$ (resp.\ $\mathbb Z^g_+$) is the subset of $\mathbb Z_{\geq0}^{g'}$ (resp.\ $\mathbb Z^g$) consisting of weakly decreasing tuples.
Let $\mu_G$ and $\mu$ be the relative positions of $M$ and $\mathbf FM$ in $G$ and $\GL_g$, respectively, as given by these bijections.
The inclusions $\varpi^2M=pM\subseteq\mathbf FM\subseteq M$ give $0\leq\mu(i)\leq2$.
Since $M/\mathbf FM$ has length $g$, we have $\mu=(2^s,1^{g-2s},0^s)$ for some $0\leq s\leq g'$.
The inclusion $G(\mathbf W(\Omega)[p^{-1}])\hookrightarrow\GL_g(\mathbf W(\Omega)[\varpi][p^{-1}])$ induces
$$
\begin{gathered}
 (\mathbb Z_{\geq0}^{g'})_+\oplus\mathbb Z\hookrightarrow\mathbb Z^g_+,\\
 (a_1,\ldots,a_{g'};d)\longmapsto(d+a_1,\ldots,d+a_{g'},d,d-a_{g'},\ldots,d-a_1).
\end{gathered}
$$
Thus $\mu_G=(1^s,0^{g'-s};1)$.

The point represented by $M$ lies in the affine Deligne--Lusztig variety $X_{\mu_G}(\mathbf F)$ for $G$ over $\mathbb Q_p$.
Let $\rho$ be the half-sum of the positive roots of $\GL_g$. Since $A_y$ is supersingular, the Newton point of $\mathbf F$ for $G$ is the central point
$\bigl(0^{g'};1\bigr)$ with respect to the valuation on $\breve{\mathbb Q}_p$ normalized by $\operatorname{val}(p)=1$.
Thus the dimension formula in \cite[Theorem~2.29]{HeSpecialADLV} gives
$$
 \dim Y\leq\operatorname{trdeg}_{\overline{\mathbb F}_p}k\leq\dim X_{\mu_G}(\mathbf F)
 \leq\frac{1}{2}\langle\rho,\mu\rangle=\frac{s(g-s)}{2}\leq\frac{g'(g'+1)}{2}.
$$
This completes the proof.
\end{proof}

\begin{lemma}\label{lem:small-fourfold-pair}
Write $y\colon\operatorname{Spec}\Omega\to Y$ for the geometric generic point of $Y$.
Suppose that $\pi(Y)\subseteq\mathscr S_8$ and $u_y$ has order $p$ with $\Phi_p(u_y)\ne0$.
Take $B_y,C_y,H_y$ as in Lemma~\ref{lem:prime-order-decomposition} and assume that $\dim B_y=\dim C_y=4$.
Write $\operatorname{rank}H_y=p^{2h}$ and $m=\dim_\Omega\operatorname{Lie}H_y$, and suppose $(h,m)\in\{(2,3),(3,3),(4,4)\}$.
Then $\dim Y\leq d_7+1=13$.
\end{lemma}

\begin{proof}
Let $\mathscr B'$ and $\mathscr C'$ be the closures of $(B_y,\lambda_{B_y})$ and $(C_y,\lambda_{C_y},u_y|_{C_y})$ in $\mathscr B_{4,p^h}^{(m)}$ and $\mathscr C_{4,p^h}^{(m)}$, respectively.
The first two inequalities in Lemma~\ref{lem:fixed-c-gluing} give $\dim Y\leq10+\min\{\dim\mathscr B',\dim\mathscr C'\}$.
After shrinking $\mathscr B'$ around $(B_y,\lambda_{B_y})$, the third inequality gives
$$
\dim Y\leq\dim\mathscr B'+\dim\mathscr C'+
\dim\underline{\operatorname{Isom}}_\Omega
\bigl((H_y,e_{\lambda_{B_y}}),(H_y,e_{\lambda_{B_y}})\bigr).
$$
Indeed, for $(B,\lambda_B)\in\mathscr B'(\overline{\mathbb F}_p)$ and $(C,\lambda_C,u_C)\in\mathscr C'(\overline{\mathbb F}_p)$, we have
\begin{align*}
 \dim\underline{\operatorname{Isom}}^{-}_{\overline{\mathbb F}_p}
 \bigl((\ker\lambda_B,e_{\lambda_B}),(\ker\lambda_C,e_{\lambda_C})\bigr)
 &\leq\dim\underline{\operatorname{Isom}}_{\overline{\mathbb F}_p}
 \bigl((\ker\lambda_B,e_{\lambda_B}),(\ker\lambda_B,e_{\lambda_B})\bigr)\\
 &\leq\dim\underline{\operatorname{Isom}}_\Omega
 \bigl((H_y,e_{\lambda_{B_y}}),(H_y,e_{\lambda_{B_y}})\bigr).
\end{align*}
The second inequality follows from upper semicontinuity on $\mathscr B'$ of the function
$(B,\lambda_B)\mapsto
\dim_{\mathrm{id}_{\ker\lambda_B}}\underline{\operatorname{Isom}}
\bigl((\ker\lambda_B,e_{\lambda_B}),(\ker\lambda_B,e_{\lambda_B})\bigr)$.

By Lemma~\ref{lem:principally-polarized-quotient},
$e_{\lambda_{B_y}}$ induces a perfect alternating
pairing on $\mathbb D(H_y)$.

Suppose that $(h,m)=(4,4)$. By Lemma~\ref{lem:small-pol-ss}, we have $\dim\mathscr B',\dim\mathscr C'\leq d^4_{4,4}=4$.
The inclusions $\ker\lambda_{B_y}\subseteq B_y[p]$ and $\ker\lambda_{C_y}\subseteq C_y[p]$ are equalities since all four group schemes have rank $p^8$.
Thus $B_y[p]\cong H_y\cong C_y[p]$ and $a(B_y)=a(C_y)$.
If $a(B_y)=1$, then $H_y$ has $p$-rank $0$ and $a$-number $1$, so its elementary sequence is $(0,1,2,3)$.
By \eqref{eq:small-bt-isometries}, we have $\dim\underline{\operatorname{Isom}}_\Omega\bigl((H_y,e_{\lambda_{B_y}}),(H_y,e_{\lambda_{B_y}})\bigr)=10-6=4$. Thus $\dim Y\leq4+4+4=12$.
If $a(B_y)\geq2$, we use the closed subscheme of $\mathscr S_4$ with $a$-number at least $2$, of dimension $d_4-d_2=3$ by \cite[Theorem~3.15]{Harashita04}.
The duality $\mathscr B_{4,p^4}^{\mathrm{ss}}\cong\mathscr B_{4,1}^{\mathrm{ss}}$ preserves the $a$-number, so $\dim\mathscr B'\leq3$.
Since the morphism forgetting $u_C$ is finite, we also have $\dim\mathscr C'\leq3$. Hence $\dim Y\leq10+3=13$.

Suppose that $(h,m)=(2,3)$ or $(3,3)$. By Lemma~\ref{lem:small-pol-ss}, we have $\dim\mathscr B',\dim\mathscr C'\leq d^3_{4,h}=4$.
Let $\mathbf F$ and $\mathbf V$ denote Frobenius and Verschiebung on $\mathbb D(H_y)$, and write $\langle\, ,\,\rangle$ for the pairing induced by $e_{\lambda_{B_y}}$.
We first show that $\dim\mathscr B'\leq3$ if every $K$ as in Lemma~\ref{lem:principally-polarized-quotient} (i) for $(B_y,\lambda_{B_y})$ satisfies $K\cong\alpha_p^h$.
Enlarge $\Omega$ if necessary and choose $K$ at a geometric generic point of the Lagrangian Grassmannian of $\ker\mathbf F/\im\mathbf V$.
Take $(D,\lambda_D,L)$ as in Lemma~\ref{lem:principally-polarized-quotient} (ii).
Define $k$ and $k'$ as in the proof of Lemma~\ref{lem:small-pol-ss} for $(B_y,\lambda_{B_y})$.
Since $L\cong K^D\cong\alpha_p^h$, the $p$-operation vanishes on $\operatorname{Lie}L$.
Thus $\operatorname{Lie}L$ lies in the $a$-dimensional kernel of the $p$-operation on $\operatorname{Lie}D$, where $a=a(D)$.
Hence $\operatorname{trdeg}_k k'\leq h(a-h)$.
By the proof of Lemma~\ref{lem:small-pol-ss}, we have
$\operatorname{trdeg}_{\overline{\mathbb F}_p}k\leq d_4-d_a$ and
$\dim\mathscr B'\leq\operatorname{trdeg}_{\overline{\mathbb F}_p}k'-\frac{(m-h)(m-h+1)}{2}$.
Thus $\dim\mathscr B'\leq\max_{h\leq a\leq4}\{d_4-d_a+h(a-h)\}-\frac{(m-h)(m-h+1)}{2}=3$.

Suppose first that $(h,m)=(3,3)$. Then $\mathbf F$ and $\mathbf V$ both have rank $3$.
The relations $\mathbf F\mathbf V=\mathbf V\mathbf F=0$ therefore give $\im\mathbf F=\ker\mathbf V$ and $\im\mathbf V=\ker\mathbf F$.
Thus $H_y$ is a polarized $\mathrm{BT}_1$.
When $H_y$ is superspecial, we have $\mathbb D(K)=\im\mathbf F=\im\mathbf V$ for any $K$ as in Lemma~\ref{lem:principally-polarized-quotient} (i) for $(B_y,\lambda_{B_y})$.
Since $\mathbf F$ and $\mathbf V$ vanish on $\mathbb D(K)$, we have $K\cong\alpha_p^3$.
Hence $\dim\mathscr B'\leq3$ and $\dim Y\leq10+\min\{\dim\mathscr B',\dim\mathscr C'\}\leq10+3=13$.
Otherwise, the elementary sequence of $H_y$ has a nonzero entry.
By \eqref{eq:small-bt-isometries}, we obtain $\dim\underline{\operatorname{Isom}}_\Omega\bigl((H_y,e_{\lambda_{B_y}}),(H_y,e_{\lambda_{B_y}})\bigr)\leq6-1=5$ and hence $\dim Y\leq4+4+5=13$.

It remains to consider the case $(h,m)=(2,3)$. Then $\mathbf F$ and $\mathbf V$ have rank $1$. Since $H_y$ is local-local, both operators are nilpotent. Hence $\mathbf F^2=\mathbf V^2=0$.
When $\im\mathbf F=\im\mathbf V$, we have $\ker\mathbf F=(\im\mathbf V)^\perp=(\im\mathbf F)^\perp=\ker\mathbf V$.
For every $K$ as in Lemma~\ref{lem:principally-polarized-quotient} (i) for $(B_y,\lambda_{B_y})$, we have $\mathbb D(K)\subseteq\ker\mathbf F\cap\ker\mathbf V$ and hence $K\cong\alpha_p^2$.
Thus $\dim\mathscr B'\leq3$ and $\dim Y\leq10+\min\{\dim\mathscr B',\dim\mathscr C'\}\leq10+3=13$.

We may further assume that $\im\mathbf F\ne\im\mathbf V$. Then $\ker\mathbf F\cap\ker\mathbf V=\im\mathbf F+\im\mathbf V$.
Choose $x\in\ker\mathbf V\setminus\ker\mathbf F$ and $y\in\ker\mathbf F\setminus\ker\mathbf V$.
Then $x,y,\mathbf F x,\mathbf V y$ form a basis of $\mathbb D(H_y)$.
Let $\Omega'$ be an algebraic closure of the function field of an irreducible component of
$\underline{\operatorname{Isom}}_\Omega\bigl((H_y,e_{\lambda_{B_y}}),(H_y,e_{\lambda_{B_y}})\bigr)$,
and let $f$ be the corresponding automorphism of $(H_y,e_{\lambda_{B_y}})$ over $\Omega'$.
The $\Omega'$-linear automorphism $\mathbb D(f)$ of $\mathbb D(H_y)\otimes_\Omega\Omega'$ commutes with $\mathbf F$ and $\mathbf V$.
Hence $\mathbb D(f)$ is determined by $\mathbb D(f)x$ and $\mathbb D(f)y$.
Since $\mathbb D(f)x\in(\ker\mathbf V)\otimes_\Omega\Omega'$ and $\mathbb D(f)y\in(\ker\mathbf F)\otimes_\Omega\Omega'$, we can write
$\mathbb D(f)x=l_1x+l_2\mathbf F x+l_3\mathbf V y$ and
$\mathbb D(f)y=l_4y+l_5\mathbf F x+l_6\mathbf V y$ with $l_1,\ldots,l_6\in\Omega'$.
%
Since $\ker\mathbf V=(\operatorname{im}\mathbf F)^\perp$,
we have
\[
0\neq\langle\mathbf F x,y\rangle
=\langle\mathbb D(f)(\mathbf F x),\mathbb D(f)y\rangle
=l_1^p l_4\langle\mathbf F x,y\rangle.
\]
Hence $l_1^p l_4=1$.
Let $k_f$ be the algebraic closure of
$\Omega(l_1,\ldots,l_6)$ in $\Omega'$.
Then $f$ is defined over $k_f$.
Since $\operatorname{trdeg}_\Omega k_f\leq5$, we have $\dim\underline{\operatorname{Isom}}_\Omega\bigl((H_y,e_{\lambda_{B_y}}),(H_y,e_{\lambda_{B_y}})\bigr)\leq5$ and $\dim Y\leq4+4+5=13$.
\end{proof}

\begin{theorem}\label{thm:main-characteristic-two}
Assume that $g\geq2$. Then
$$
 \dim(\mathscr S_g\setminus V)=
 {\let\quad\enspace\begin{cases}
  4 & \text{if } g=4,\\
  8 & \text{if } g=6,\\
  \left\lfloor\frac{(g-1)^2}{4}\right\rfloor+1 & \text{otherwise}
 \end{cases}},
 \;
 \operatorname{codim}_{\mathscr S_g}(\mathscr S_g\setminus V)=
 \begin{cases}
  0 & \text{if } g=4,\\
  1 & \text{if } g=6,\\
  \left\lfloor\frac g2\right\rfloor-1 & \text{otherwise}.
 \end{cases}
$$
\end{theorem}

\begin{proof}
By Lemma~\ref{lem:small-genus-two}, the dimension formula holds for $2\leq g\leq6$, and $\dim(\mathscr S_g\setminus V)\geq d_{g-1}+1$ for $g\geq7$.
Thus it suffices to prove that $\dim(\mathscr S_g\setminus V)\leq d_{g-1}+1$ for $g\geq7$.
By Lemma~\ref{lem:reduction} and the finiteness of $\pi$, this bound follows if we show that $\dim Y\leq d_{g-1}+1$
when $\pi(Y)\subseteq\mathscr S_g$, $u_y\ne\pm1$, and either $u_y$ has prime order or $u_y^2=-1$.
If $\operatorname{ord}(u_y)=\ell$ for a prime $\ell\ne p$, then $\dim Y\leq d_{g-1}$ by Proposition~\ref{prop:tame}.
If $u_y^2=-1$, then by Lemma~\ref{lem:two-pure-unitary} we have
$\dim Y\leq\frac{g'(g'+1)}{2}\leq d_{g-1}+1$, where $g'=\lfloor\frac{g}{2}\rfloor$.
Thus we may assume that $\operatorname{ord}(u_y)=p$. Since $p=2$ and $u_y\ne-1$, we have $\Phi_p(u_y)\ne0$.
We use the notation of Lemma~\ref{lem:small-characteristic-common-bound}.
By Lemma~\ref{lem:small-characteristic-common-bound} (ii)(1), we may assume that $h>0$.
The involution $(x,u)\mapsto(x,-u)$ preserves $\dim Y$ and interchanges $B_y$ and $C_y$. We may therefore assume $b\leq c$.

Suppose first that $s=1$.
Since $b\leq c$ and $1\leq h\leq b$, we have $b=h=1$ and $c=g-1$.
By the first inequality in Lemma~\ref{lem:fixed-c-gluing} and the bound in Lemma~\ref{lem:small-pol-ss}, we have
$\dim Y\leq1+\dim\mathscr C_{c,p}^{0,\mathrm{ss}}\leq1+d_{c,1}=d_{g-1}+1$.

Now suppose $s\geq2$.
Let $\mathscr B'$ and $\mathscr C'$ be the closures of the points $(B_y,\lambda_{B_y})$ and $(C_y,\lambda_{C_y},u_y|_{C_y})$
in $\mathscr B_{b,p^h}^{(m)}$ and $\mathscr C_{c,p^h}^{(m)}$, respectively.
In Lemma~\ref{lem:small-characteristic-common-bound} (i), we take $\delta_B=d^m_{b,h}$ and $\delta_C=d^m_{c,h}$ by Lemma~\ref{lem:small-pol-ss}.
By Lemma~\ref{lem:small-characteristic-common-bound} (ii), it remains to consider $2\leq s\leq t\leq8$, with $s=2$ when $t=8$.
We have $b+c=g\geq7$ by Lemma~\ref{lem:prime-order-decomposition} (ii).
Since $h>0$, we have $1\leq h\leq m\leq\min(2h,s)$ by Lemma~\ref{lem:small-characteristic-common-bound} (i).
There are $146$ tuples $(b,c,h,m)$ satisfying these conditions.
For every tuple $(b,c,h,m)$ other than $(2,6,2,2)$, $(6,6,4,4)$, $(4,4,2,3)$, $(4,4,3,3)$, and $(4,4,4,4)$, direct calculation gives
$$
 \min\left\{\frac{b(b+1)}{2}+\delta_C,\,
 \delta_B+\frac{c(c+1)}{2},\,\delta_B+\delta_C+\frac{m(m+1)}{2}\right\}\leq d_{b+c-1}+1.
$$

Suppose that $(b,c,h,m)=(2,6,2,2)$ or $(6,6,4,4)$.
By Lemma~\ref{lem:small-pol-ss-two}, we have $\dim\mathscr B_{6,p^h}^{(m)}\leq10$.
The morphism $\mathscr C_{6,p^h}^{(m)}\to\mathscr B_{6,p^h}^{(m)}$ that forgets $u_C$ is finite. Hence $\dim\mathscr C'\leq10$.
By Lemma~\ref{lem:small-characteristic-common-bound} (i) with $\delta_C=10$, we have $\dim Y\leq\tfrac{b(b+1)}{2}+10$.
Hence $\dim Y\leq3+10=d_7+1$ for $(2,6,2,2)$ and $\dim Y\leq21+10=d_{11}+1$ for $(6,6,4,4)$.

For $(b,c,h,m)\in\{(4,4,2,3),(4,4,3,3),(4,4,4,4)\}$, we have $\dim Y\leq d_7+1$ by Lemma~\ref{lem:small-fourfold-pair}.
This finishes the proof.
\end{proof}

\let\originalthebibliography\thebibliography
\renewcommand{\thebibliography}[1]{%
  \originalthebibliography{#1}%
  \small
  \setlength{\itemsep}{2pt}%
  \setlength{\parskip}{0pt}%
  \setlength{\parsep}{0pt}%
}
\bibliographystyle{myamsplain}
\bibliography{extra_automorphisms_short}
\end{document}